\documentclass[11pt]{article}

\usepackage{amsthm,amsmath,amsfonts,amssymb, hyperref,authblk}
\usepackage{subfigure}
\usepackage{graphicx}
\usepackage{mathrsfs}
\usepackage{xcolor}
\usepackage{bm}
\usepackage{cases}
\usepackage{booktabs}
\usepackage{array}
\usepackage{siunitx}
\usepackage{scrtime}
\usepackage{mwe} % new package from Martin scharrer
\usepackage{caption}
\usepackage{graphics}
\usepackage{caption}
\usepackage{float}
\usepackage{stmaryrd}
\usepackage{xparse}
\usepackage[utf8]{inputenc}

\usepackage{mathptmx}
\usepackage{cases}
\usepackage{amssymb}
\usepackage{float}

\usepackage{multirow}
 \usepackage{algorithm}
\usepackage{algorithmic}
\def\ds{\displaystyle}

\usepackage{epstopdf}

 \newtheorem{thm}{Theorem}[section]
\newtheorem{lmm}[thm]{Lemma}
\newtheorem{Proposition}[thm]{Proposition}

\newtheorem{dfntn}[thm]{Definition}
\newtheorem{Notation}[thm]{Notation}
\newtheorem{remark}[thm]{\bf Remark\/}
\newtheorem{Example}{\bf Example\/}
\numberwithin{equation}{section}
\newtheorem{theorem}[thm]{Theorem}

\numberwithin{equation}{section}

\graphicspath{{Figures/}} % specify the location of the folder containing your figures

\newcommand*{\email}[1]{%
    \normalsize\href{mailto:#1}{#1}\par
    }
\title{Here is the title}
\author{Imed  Mahfoudhi}
\affil{University of Monastir, LR Analysis and Control of PDEs, LR22ES03.
National Engineering School of Monastir (ENIM), 5019 Monastir, Tunisia. \\ \email{imed.mahfoudi@enim.u-monastir.tn}, \email{mahfoudhi.imed5@gmail.com}}

\begin{document}

\title{\bf A Newton collocation method for fractional differential equations}
%Newton collocation for fractional derivatives }% A Newton collocation framework for fractional integrals and derivatives: differentiation matrices and applications to FODE and FPDE }
%Efficient Numerical Approximation of Fractional Derivatives with Applications to FODE and FPDE}% 

%%%%%\author{ Imed  Mahfoudhi }
\maketitle

\begin{abstract}
In this paper, we present a new approach to approximate fractional integrals and derivatives (Caputo and Riemann--Liouville) of order \(0\le \alpha\le 1\) based only on nodal data on a chosen collocation set, with boundary corrections included when endpoints are omitted. We first introduce the linear relation between the Newton polynomial interpolation of a given function and the corresponding data points. This relation allows us to construct a direct fractional approximation of fractional integrals and derivatives using the given data. Next, we derive the fractional Newton differentiation matrix applicable
to fractional and ordinary derivatives of order \(0\le \alpha\le 1\); it reduces to the identity matrix for \(\alpha=0\) and to the classical Chebyshev differentiation matrix for \(\alpha=1\). Finally, we validate this approach with three applications and compare it to existing results: computing the derivative of a function, solving a nonlinear fractional differential equation (FODE), and solving a time--space fractional partial differential equation (FPDE). The theoretical error analysis predicts super-exponential convergence for entire data, geometric convergence for analytic data on Chebyshev nodes, and algebraic convergence for limited-smoothness data, while equidistant nodes are limited by the Runge phenomenon. Our numerical results confirm these predicted rates and show stability of the collocation method in the
limits \(\alpha\to 0\) and \(\alpha\to 1\).

\vspace{0.2cm}
\end{abstract}

%\begin{abstract}
%In this paper, we present a new approach to approximate fractional integrals/derivatives (Caputo and Riemann--Liouville) of order $0\leq \alpha \leq 1$ based only on nodal data on a chosen collocation set, with boundary corrections included when endpoints are omitted. We first introduce the linear relation between the Newton polynomial interpolation of a given function and the corresponding data points. This relation allows us to construct a direct fractional approximation of fractional integrals and derivatives using the given data. Next, we derive the fractional Newton  differentiation matrix applicable to fractional and ordinary derivatives of order $0\leq \alpha \leq 1$. Finally, we validate this approach with three applications and compare it to existing results : computing the derivative of a function, solving a\textit{nonlinear fractional differential equation}(FDE) defined by a fractional derivative, and solving an \textit{time–space fractional partial differential equation}. Our numerical results confirm the exponential convergence of the proposed collocation method and its stability for the ordinary derivatives.

%%%%%%%%%%%%%%%%%%%%%%%%%%%%%%%%%%%%%%%%%%%%%%%%%%%%%%%%%%%%%%%%%%%%%%%%%%%%%%%%%%%%%%%%%%%%%%%%%%%%%%%%%%%%%%%%%%%%%%%%%%%%%%%%%%%

\vspace{0.2cm}
%\noindent {\bf Keywords:}  Fractional derivative Caputo/Riemann--Liouville, Newton differentiation matrix, Fractional collocation method, Numerical approximation.
%\end{abstract}

%\tableofcontents

%%%%%%%%%%%%%%%%%%%%%%%%%%%%%%%%%%%%%%%%%%%%%%%%%%%%%%%%%%%%%%%%%%%%%%%%%%%%%%%%%%%%%%%%%%%%%%%%%%%%%%%%%%%
\section{Introduction}
\label{Section1}
%%%%%%%%%%%%%%%%%%%%%%%%%%%%%%%%%%%%%%%%%%%%%%%%%%%%%%%%%%%%%%%%%%%%%%%%%%%%%%%%%%%%%%%%%%%%%%%%%%%%%%%%%%%

In recent years, the fractional calculus has gained significant attention due to its applications in diverse fields such as Viscolasticity \cite{RefIntroVISCO}, engineering \cite{RefBIO} and continuum mechanics \cite{Ref13}. This includes modeling viscous fluid flows, porous or fractured media, bioengineering applications, and viscoelastic materials that exhibit cumulative memory effects. The anomalous diffusion patterns observed in complex transport phenomena often require the use a nonlocal operator in mathematical modeling \cite{RefInt4,RefInt16}. This operator is employed to approximate the anomalous diffusion terms by fractional Laplacian.  Riascos and Mateos recently introduced the concept of {\it fractional random walk} in the context of Markovian processes on undirected networks to generalize the classical {\it random walk} models discussed in their papers \cite{RefIntro28, RefIntro29}. The notation of fractional derivatives has been rapidly applied to numerous fractional partial differential equations (FPDEs). Many fractional differential equations are studied in \cite{Podlubny, Ref26,Kilbas}, such as the time-fractional equation and fractional diffusion equation. Thereafter, a number of numerical approximations to solve the new fractional models appear, can be classified as follows.

\begin{itemize}
\item \textbf{Fractional Finite Difference Method (FFDM)} : Since Anton Karl Grunwald's work in 1867 \cite{GRUNWALD1867}, the representation of fractional derivatives has commonly relied on the use of a finite difference quotient. This approach has been widely applied in a number of studies, providing first-rate accuracy \cite{Podlubny}. Next, a L1 formula has been proposed to approximate the fractional derivatives of order $0<\alpha<1$, providing with order $2-\alpha$ in \cite{INTRORef14, Guang}.  In a related work, Sun and Wu \cite{Ref32} developed a difference scheme that approximates a time-fractional derivative with an order of $3-\alpha$. The main disadvantage of these approaches is the compromise between precision and the high cost of computation with long-range memory is allowed when resolving fractional ODEs and/or PDEs. This challenge indicates that global schemes, such as spectral methods or collocation methods, are more suitable for numerically approximating fractional differential equations.

\item \textbf{Fractional Spectral Method (FSM)} : The first development of spectral methods for fractional PDEs was carried out by Li and Xu \cite{Ref19} for the numerical solution of the time fractional diffusion equation. They demonstrated exponential convergence using the time/space spectral approach. However, this approach requires a substantial amount of computational memory, and it has been observed by the same authors and \cite{Zayernouri} that the stiffness and mass matrices become dense and ill-conditioned when the fractional order $\alpha$ tends to zero. Several approaches have been developed using the decomposition of the fractional derivatives into an orthogonal basis defined by fractional polynomials, such as Jacobi fractional polynomials. Zayernouri and Karniadakis have developed spectral element methods of Petrov-Galerkin (PG) type for fractional differential equations, demonstrating exponential accuracy based on the fractional Sturm-Liouville problem \cite{Zayernouri2}. Recently Tianyi and Marco \cite{Tianyi} have been utilized Jacobi fractional polynomials to solve fractional integral equations,  and further related work can be found in \cite{NewWork}.

\item \textbf{Fractional Collocation Method (FCM)} : The collocation method was initially introduced in the field of fractional differential equations by Rawashdeh in \cite{Rawashdeh} for numerical solution of fractional integro-differential equations by spline polynomial functions, which offer a relatively straightforward approach and have the potential to overcome the challenges mentioned earlier. Additionally, Khader \cite{Ref14} presented a Chebyshev collocation method for discretizing the space-fractional diffusion equation. Furthermore, Khader and Hendy in \cite{Ref15} proposed a Legendre pseudospectral method for fractional delay differential equations. Several subsequent publications have been published, adopting a similar approach, for example \cite{Zayernouri, JiaoWang}. 
\end{itemize}

For this purpose, we have developed an optimal fractional collocation method, utilizing Newton polynomial approximations on a given collocation set, to achieve accurate approximations of fractional integrals and derivatives. The \textit{originality} of this approach stems from its formulation as a general approximation tool that can be extended to other nonlinear fractional partial differential equations, offering a simple framework for approximating fractional derivatives and ensuring stability with respect to the limit of the fractional order $\alpha$.

In contrast to previous approaches such as the FFDM or FSM, our approach employs Newton polynomial interpolation techniques to derive explicit formulas for right and left fractional integrals. This provides accurate approximations of fractional and ordinary derivatives using only the data at the interpolation points. Consequently, we obtain explicit approximations for fractional derivatives of order $0\leq \alpha\leq 1$, for any collocation points, defined via a Newton differentiation matrix. The effectiveness of the proposed method is confirmed through numerical comparisons across various applications of fractional calculus. The results demonstrate that the approach accurately approximates fractional integrals and derivatives, making it a valuable tool for solving fractional differential equations.

The organization of the paper is as follows: In section \ref{Section2}, we provide preliminary definitions of fractional calculus for different approaches. In section \ref{Section3}, we introduce our proposed approximation for fractional integrals and derivatives at arbitrary collocation points within $(0,T)$, and we derive the corresponding Newton fractional differentiation matrix, which generalizes the differentiation matrix used for ordinary derivatives. Section \ref{Section4} presents a numerical investigation of the performance of our proposed method using different collocation sets, including Equidistant points, Chebyshev roots, and Chebyshev-Gauss-Labatto roots, we also provide comparisons with other works to solve FODE and FPDE examples and we show that our approach has several advantages, such as ease of implementation and higher precision of error.

%%%%%%%%%%%%%%%%%%%%%%%%%%%%%%%%%%%%%%%%%%%%%%%%%%%%%%%%%%%%%%%%%%%%%%%%%%%%%%%%%%%%%%%%%%%%%%%%%%%%%
\section{Definitions and preliminary concepts}
\label{Section2}
%%%%%%%%%%%%%%%%%%%%%%%%%%%%%%%%%%%%%%%%%%%%%%%%%%%%%%%%%%%%%%%%%%%%%%%%%%%%%%%%%%%%%%%%%%%%%%%%%%%%%

This section deals with basic notations and preliminary concepts for the fractional derivative formulas derived from Caputo and Riemann--Liouville approaches \cite{Podlubny, Ref11}, as well as polynomial approximations based on Newton approximation techniques of a given function

\begin{dfntn}\label{Definition}
Let $\alpha$ be any positive real number and $n$ be a natural number such that $n-1< \alpha \leq n$. Let $f(t)$ be a continuous function on the interval $(0,T)$. The right-sided and left-sided fractional integral and derivatives of order $\alpha$ for a continuous function $f$ are defined as follows:

\begin{enumerate}

\item[a)] The Riemann--Liouville left and right-sided fractional integrals, are defined for $0<\beta <1$ by

\begin{eqnarray}
I^{\beta}_{L}f(t)=\frac{1}{\Gamma(\beta)}\int_{0}^{t}{ \frac{f(s)}{(t-s)^{1-\beta }} ds},\;\;\; \mbox{and}\;\;\; I^{\beta}_{R}f(t)=\frac{1}{\Gamma(\beta)} \int_{t}^{T}\frac{f(s)}{(s-t)^{1-\beta}}ds, \;\;\; t>0
\end{eqnarray}

\item[b)]  The left-sided Riemann--Liouville fractional derivative is given by 

\begin{eqnarray}
{}^{RL}\! D_{0^{+}}^{\alpha}f(t)=D^{(n)}oI^{n-\alpha}_{L}f(t)=\left(\frac{d}{dt}\right)^{(n)}\left(\frac{1}{\Gamma(n-\alpha)}\int_{0}^{t}{\frac{f(s)}{(t-s)^{1-n+\alpha}}ds}\right), \;\;\; t>0
\label{FractionDerivative}
\end{eqnarray}

\item[c)] The right-sided Riemann--Liouville fractional derivative is given by

\begin{eqnarray}
{}^{RL}\! D_{T^{-}}^{\alpha}f(t)=(-1)^{(n)} D^{(n)}oI^{n-\alpha}_{R}f(t)=\ds (-1)^{(n)}\left(\frac{d}{dt}\right)^{(n)}\left(\frac{1}{\Gamma(n-\alpha)}\int_{t}^{T}{\frac{f(s)}{(s-t)^{1-n+\alpha}}ds}\right), \;\;\; t<T
\label{RightFractionDerivative}
\end{eqnarray}

\item[d)] The left and right-sided Caputo fractional derivatives are given, respectively, by

\begin{eqnarray}
{}^{C}\! D_{0^{+}}^{\alpha}f(t)=I^{n-\alpha}_{L}\big( D^{(n)}f\big)(t); \;\;\; \mbox{and} \;\;\; {}^{C}\! D_{T^{-}}^{\alpha}f(t)=(-1)^{n}I^{n-\alpha}_{R}\big( D^{(n)}f\big)(t).
\label{CaputoDerivatives}
\end{eqnarray}
\end{enumerate}
In the definitions (\ref{FractionDerivative}), (\ref{RightFractionDerivative}) and (\ref{CaputoDerivatives}), the operator $D^{(n)}$ denotes the usual derivatives of order $n$.
\end{dfntn}

\begin{Proposition}\label{Remak0}

Let $\alpha > 0$ such that there exists $n-1<\alpha \leq n$ and a function $f$ that is absolutely continuous, with continuous derivatives up to order $(n-1)$. The link between  Caputo and Riemann--Liouville fractional derivatives are illustrated by the relation

\begin{enumerate}
\item[i)] The fractional derivative on the left-sided can be written as  

\begin{eqnarray}
\begin{array}{lll}
{}^{C}\! D_{0^{+}}^{\alpha}f(t)&=& {}^{RL}\! D_{0^{+}}^{\alpha}f(t) - \ds\sum_{k=0}^{n-1}{\frac{f^{(k)}(0)}{\Gamma(k+1-\alpha)} t^{k-\alpha}}. 
\end{array}
\end{eqnarray}

\item[ii)] The fractional derivative on the right-sided can be written as 

\begin{eqnarray}
\begin{array}{lll}
{}^{C}\! D_{T^{-}}^{\alpha}f(t)= {}^{RL}\! D_{T^{-}}^{\alpha}f(t) -\ds \sum_{k=0}^{n-1}{\frac{(-1)^{k} f^{(k)}(T)}{\Gamma(k+1-\alpha)} (T-t)^{k-\alpha}}.
\end{array}
\end{eqnarray}

\end{enumerate}
\end{Proposition}

%%%%%%%%%%%%%%%%%%%%%%%%%%%%%%%%%%%%%%%%%%%%%%%%%%%%%%%%%%%%%%%%%%%%%%%%%%%%%%%%%%%%%%%%%%%%%%%%%%%%%%%%%

Consider a function $f$ of class $C^{N}$ evaluated at $N$ discretization points $t_1, t_2, \ldots, t_{N}$.  The Newton interpolation polynomial represented by divided differences coefficients is known as Newton's polynomial, which was first introduced by Newton in 1676. Its expression is given by:

\begin{eqnarray}
P_{N}(t)=f(t_{1})+\sum_{k=1}^{N-1} f[t_1, \cdots, t_{k+1}]Q_{k}(t)
\label{NewtonPoly}
\end{eqnarray}
 
For $k=1,\cdots,N$, the polynomial $Q_{k}(t)=\ds \prod_{i=1}^{k} (t-t_i)$ and $ f[t_1,\cdots, t_{k}]$ denotes the $k$-th divided difference of $f$. The error of the Newton's interpolation polynomial is given by

\begin{eqnarray}
 \forall t\in[0,T];\;\;\; \exists \xi_{t}\;\;|\;\;  f(t)-P_{N}(t) = \ds  \frac{f^{(N)}(\xi_{t})}{N!}Q_{N}(t).
\label{ErrorLagrange}
\end{eqnarray}

By definition of interpolation, one can easily find

\begin{eqnarray}
f(t_{j})-f(t_{1}) = f[t_1, t_{2}]Q_{1}(t_{j}) +\cdots +  f[t_1, \cdots, t_{j}] Q_{j-1}(t_{j}),\;\;\; \mbox{for}\;\; j=2, \cdots,N. 
\end{eqnarray}

This allows us to represent the linear system in matrix form as follows.

\begin{eqnarray}
\textbf{M}_{New} {\textbf{DF}}= {\textbf{F}}
\end{eqnarray}

where

\begin{eqnarray}
\textbf{M}_{New}=\left(\begin{array}{lllll}
 Q_{1}(t_{2}) & 0            &\cdots & 0\\
 Q_{1}(t_{3}) & Q_{2}(t_{3}) &\cdots & 0\\
\vdots\\
 Q_{1}(t_{N}) & \cdots      &        & Q_{N-1}(t_{N}) \\
\end{array}\right),\;\; {\textbf{DF}}=\left(\begin{array}{lll}
f[t_{1}, t_{2}] \\
\vdots\\
f[t_{1}, \cdots, t_{N}]\\
\end{array}\right)\;\;\; \mbox{and} \;\;\;{\textbf{F}}=\left(\begin{array}{lll}
f(t_{2}) -f(t_{1}) \\
\vdots\\
f(t_{N}) -f(t_{1})\\
\end{array}\right).
\label{MatrixNewton}
\end{eqnarray}

The result presented below is worthy of mention since it establishes a direct linear relationship between the divided differences and a conventional discretization method.

%%%%%%%%%%%%%%%%%%%%%%%%%%%%%%%%%%%%%%%%%%%%%%%%%%%%%%%%%%%%%%%%%%%%%%%%%%%%%%%%%%%%%%%%%%%%%%%%%%%%%%%%
\begin{Notation}
Throughout this work, we use the following notations

\begin{itemize}
\item For a nonnegative real number $T>0$ and a given function $f$, we denote by $f_{T}(t)=f(T-t)$ for any $t\in (0,T)$.

\item For a fixed integer $k$, we define $S_{0}^{k}=1$ and for $j=1,\cdots,k$ :

\begin{eqnarray}
S_{j}^{k}:= \sum_{1\leq i_1 < \dots < i_j \leq k}{t_{i_1} \dots t_{i_j}}, \;\;\;\;
\label{Skj}
\end{eqnarray}
 with the convention  $ S_{j}^{k}:=0 \;\; \mbox{for}\;\; j>k$

For any discretization of the interval $(0, T)$ using points $\big\{t_{1},\cdots, t_{k}\big\}$ such that $t_{1}=0$, it is observed that $S_{k}^{k}=0$.
\end{itemize}

\end{Notation}
%%%%%%%%%%%%%%%%%%%%%%%%%%%%%%%%%%%%%%%%%%%%%%%%%%%%%%%%%%%%%%%%%%%%%%%%%%%%%%%%%%%%%%%%%%%%%%%%%%%%%%%%%%
%%%%%%%%%%%%%%%%%%%%%%%%%%%%%%%%%%%%%%%%%%%%%%%%%%%%%%%%%%%%%%%%%%%%%%%%%%%%%%%%%%%%%%%%%%%%%%%%%%%%%%%%%%
\section{Newton approximation for fractional derivatives}
\label{Section3}
%%%%%%%%%%%%%%%%%%%%%%%%%%%%%%%%%%%%%%%%%%%%%%%%%%%%%%%%%%%%%%%%%%%%%%%%%%%%%%%%%%%%%%%%%%%%%%%%%%%%%%%%%%
In this section, we introduce a Newton approximation method to estimate both the left and right fractional integrals and derivatives. More precisely, concise and explicit formula for approximating integrals and fractional derivatives. Throughout this section, we denote $t_{1},\cdots, t_ {N} $ $N$-distinct discretization points for the interval $(0,T)$.

%%%%%%%%%%%%%%%%%%%%%%%%%%%%%%%%%%%%%%%%%%% Main Results %%%%%%%%%%%%%%%%%%%%%%%%%%%%%%%%%%%%%%%%%%%%%%%%%

%%%%%%%%%%%%%%%%%%%%%%%%%%%%%%%%%%%%%%%%%%%%%%%%%%%%%%%%%%%%%%%%%%%%%%%%%%%%%%%%%%%%%%%%%%%%%%%%%%%%%%%%%%
\begin{theorem}\label{TheoremNewton}
%Let $f$ be a function defined on the interval $(0,T)$ evaluated at $N$ discretization points $t_1,\cdots,t_N$, assume $t_{1}=0$ we have:

Let $f$ be a function defined on $[0,T]$, and let $0 = t_1 < t_2 < \cdots < t_N \le T$ be $N$ discretization points.
Then we have:

\begin{enumerate}
\item[a)] The approximation of the left-sided Caputo fractional derivative of order $0 \leq \alpha\leq 1$ is given by.

\begin{eqnarray}
\widetilde{ {}^{C}\! D_{0^{+}}^{\alpha}}f(t)  =\sum_{k=1}^{N-1}{ A^{k}_{1}(t) f[t_{1},\cdots t_{k+1}]},\;\;\; \mbox{where} \;\;\;  A^{k}_{1}(t)=\sum_{j=1}^{k}{\frac{j!(-1)^{k-j}  S_{k-j}^{k} }{\Gamma(j+1-\alpha)}   t^{j-\alpha}}. 
\end{eqnarray}

\item[b)] The approximation of the right-sided Caputo fractional derivative of order $0\leq \alpha \leq 1$ is given by.

\begin{eqnarray}
\widetilde{ {}^{C}\! D_{T^{-}}^{\alpha}}f(t) =+ \sum_{k=1}^{N-1}{ B^{k}_{1}(t) f_{T}[t_{1},\cdots t_{k+1}] }, \;\; \; \mbox{where}\;\;  B^{k}_{1}(t)=\sum_{j=1}^{k}{ \frac{j! (-1)^{k-j}  S_{k-j}^{k}}{\Gamma(j+1-\alpha)}   (T-t)^{j-\alpha}}.
\end{eqnarray}

\end{enumerate}
\end{theorem}

In order to prove the previous theorem, we start by providing some preliminary results that are required for our analysis. The proof of the theorem will be presented in subsection \ref{ProofTheorem31}

%%%%%%%%%%%%%%%%%%%%%%%%%%%%%%%%%%%%%%%%%%%%%%%%%%%%%%%%%%%%%%%%%%%%%%%%%%%%%%%%%%%%%%%%%%%%%%%%%%%%%%%%%
\subsection{Preliminary lemmas}

%%%%%%%%%%%%%%%%%%%%%%%%%%%%%%%%%%%%%%%%%%%%%%%%%%%%%%%%%%%%%%%%%%%%%%%%%%%%%%%%%%%%%%%%%%%%%%%%%%%%%%%%%
\begin{lmm}\label{Lemma2}
For a given set of discretization points $t_{1}, \cdots, t_{N}$ and  $0<\beta <1$, the left-sided fractional integral of the product function $Q_{k}(t)=\prod_{i=1}^{k}(t-t_i)$ can be expressed as follows 

\begin{eqnarray}
I_{L}^{\beta}Q_{k}(t)=\frac{Q_{k}(0)}{\Gamma(1+\beta)}t^{\beta} +\sum_{j=1}^{k}{ \frac{j! (-1)^{k-j}  S_{k-j}^{k}}{\Gamma(j+1+ \beta)} t^{j+\beta}}, \;\;\; \mbox{for}\;\; 1\leq k \leq N-1.
\label{AppLefttFracIntegral}
\end{eqnarray}

\end{lmm}

\begin{proof}From the definition of the left-sided fractional integral of the function $Q_{k}$ can be transformed  as follows:

\begin{eqnarray}
I_{L}^{\beta}Q_{k}(t)=\frac{t^{\beta}}{\Gamma(\beta)} \int_{0}^{1}{\frac{ \prod_{i=1}^{k}(tu-t_{i})}{(1-u)^{1-\beta}}  du}.
\label{EquationINTEG} 
\end{eqnarray}

From (\ref{Skj}), the product $Q_{k}$ can be expanded as a polynomial function by multiplying out the terms as follows

\begin{eqnarray}
Q_{k}(u)=\sum_{j=0}^{k}(-1)^{k-j}S_{k-j}^k u^{j}.
\label{EquationProd}
\end{eqnarray}

Thus, we can obtain the explicit form of the fractional integral by substituting equation (\ref{EquationProd}) into (\ref{EquationINTEG}), and replacing the integral over $(0,1)$ by the Beta function $B(.,.)$  and use the property $ B(x,y)=\frac{\Gamma(x)\Gamma(y)}{\Gamma(x+y)}$. Therefore

\begin{eqnarray}
I_{L}^{\beta}Q_{k}(t)=\frac{Q_{k}(0)}{\Gamma(1+\beta)}t^{\beta} +\sum_{j=1}^{k}{ \frac{j! (-1)^{k-j}  S_{k-j}^{k}}{\Gamma(j+1+\beta)} t^{j+\beta}}.
\end{eqnarray}
Thus, we conclude the proof of the Lemma.

%%%%%%%%%%%%%%%%%%%%%%%%%%%%%%%%%%%%%%%%%%%%%%%%%%%%%%%%%%%%%%%%%%%%%%%%%%%%%%%%%%%%%%%%%%%%%%%%%%%%%%%%%
\end{proof}

%%%%%%%%%%%%%%%%%%%%%%%%%%%%%%%%%%%%%%%%%%%%%%%%%%%%%%%%%%%%%%%%%%%%%%%%%%%%%%%%%%%%%%%%%%%%%%%%%%%%%%%%%
%\subsection{Approximation of fractional integrals}% Approximation of the left-sided fractional integral}
%%%%%%%%%%%%%%%%%%%%%%%%%%%%%%%%%%%%%%%%%%%%%%%%%%%%%%%%%%%%%%%%%%%%%%%%%%%%%%%%%%%%%%%%%%%%%%%%%%%%%%%%%

\begin{lmm}[left-sided fractional integral]
\label{Lemma3}
The approximation of the left-sided fractional integral of order $0\leq \beta \leq 1$ for a function $f$ evaluated at the discretization  points $t_1=0,\dots,t_N$ is expressed as follows:

\begin{eqnarray}
\widetilde{ I^{\beta}_{L}}f(t)=\frac{f(0)}{\Gamma(1+\beta)}t^{\beta} +\sum_{k=1}^{N-1}{ A_{k}(t)f[t_{1},\cdots t_{k+1}] } ;\;\;\; \mbox{where}\;\;\; A_{k}(t)= \sum_{j=1}^{k}{ \frac{j! (-1)^{k-j}  S_{k-j}^{k} }{\Gamma(j+1+\beta)}  t^{j+\beta}}. 
\label{AppRightFracIntegral}
\end{eqnarray}

\end{lmm}

\begin{proof}

Given a set of discretization points $t_1, \cdots, t_N$, we can approximate the function $f$ using the Newton interpolation polynomial $P_{N}$ defined in \eqref{NewtonPoly}. In fact, due to the linearity of the left-sided fractional Riemann--Liouville integral of order $0\leq \beta \leq 1$ over the interval $(0,t)$, one can obtain the following result:

\begin{eqnarray}
\begin{array}{llll}
\widetilde{ I_{L}^{\beta}}f(t)=  \frac{f(0)}{\Gamma(1+\beta)}t^{\beta} +\ds \sum_{k=1}^{N-1} f[t_1, \cdots, t_{k+1}]I_{L}^{\beta} Q_{k}(t)  
\end{array}
\end{eqnarray}

From Lemma \ref{Lemma2}, one can obtain the desired outcome.

\end{proof}

%%%%%%%%%%%%%%%%%%%%%%%%%%%%%%%%%%%%%%%%%%%%%%%%%%%%%%%%%%%%%%%%%%%%%% right Integral fractionnaire %%%%%%%%%%%%%%%%%%%%%%%%%

\begin{lmm}[right-sided fractional integral]
\label{Lemma4}
The approximation of the right-sided fractional integral of order $0\leq \beta \leq 1$ for a function $f$ evaluated at the discretization points  $t_1=0,\dots,t_N$ is expressed as follows:

\begin{eqnarray}
\widetilde{I^{\beta}_{R}}f(t)=  \frac{f(T)}{\Gamma(1+\beta)}(T-t)^{\beta} + \sum_{k=1}^{N-1}{B_{k}(t)f_{T}[t_{1},\cdots t_{k+1}]  }\;\;\; \mbox{where} \;\;\; B_{k}(t)=\sum_{j=1}^{k}{ \frac{j! (-1)^{k-j}  S_{k-j}^{k}}{\Gamma(j+1+\beta)} (T-t)^{j+\beta}}. 
\label{ApprightFracIntegral}
\end{eqnarray}

\end{lmm}

%%%%%%%%%%%%%%%%%%%%%%%%%%%%%%%%%%%%%%%%%%%%%%%%%%%%%%%%%%%%%%%%%%%%%%%%%%%%%%%%%%%%%%%%%%%%%%%%%%%%%%%%%%%%%%

\begin{proof}

By applying the change of variable $u=T-s$ to the right-sided fractional integral of order $0\leq \beta \leq 1$, we can establish the relationship between the right-sided and left-sided fractional integrals as follows:

\begin{eqnarray}
I^{\beta}_{R}f(t)=I^{\beta}_{L}f_{T}(T-t).
\end{eqnarray}

Then, making use Lemma \ref{Lemma3}, deduce the desired result

\begin{eqnarray}
\widetilde{ I^{\beta}_{R}}f(t)= \frac{f(T)}{\Gamma(1+\beta)}(T-t)^{\beta} + \sum_{k=1}^{N-1}{ B_{k}(t)f_{T}[t_{1},\cdots t_{k+1}] }. 
\end{eqnarray}

\end{proof} 

%%%%%%%%%%%%%%%%%%%%%%%%%%%%%%%%%%%%%%%%%%%%%%%%%%%%%%%%%%%%%%%%%%%%%%%%%%%%%%%%%%%%%%%%%%%%%%%%%%%%%%%%%%%%%%%%%%%%%%%%%%
%                                              End proof.
%%%%%%%%%%%%%%%%%%%%%%%%%%%%%%%%%%%%%%%%%%%%%%%%%%%%%%%%%%%%%%%%%%%%%%%%%%%%%%%%%%%%%%%%%%%%%%%%%%%%%%%%%%%%%%%%%%%%%%%%%%
\subsection{Proof of Theorem \ref{TheoremNewton}}
\label{ProofTheorem31}
Based on the definition provided in \ref{Definition}, the left-sided Riemann--Liouville fractional derivative, can be expressed as the first derivative of the fractional integral.

\begin{eqnarray}
\widetilde{ {}^{RL}\! D_{0^{+}}^{\alpha}}f(t)= \frac{d }{dt}\Big(\widetilde{ I^{1-\alpha}_{L}}f(t)\Big) \;\;\; \mbox{and}\;\;\; \widetilde{ {}^{RL}\! D_{T^{-}}^{\alpha}}f(t)= -\frac{d }{dt}\Big(\widetilde{ I^{1-\alpha}_{R}}f(t)\Big). 
\end{eqnarray}

We can apply the first derivative to the results obtained in Lemmas \ref{Lemma3} and \ref{Lemma4} for $\beta =1-\alpha$.  Therefore, we have

\begin{eqnarray}
\begin{array}{lll}
\widetilde{ {}^{RL}\! D_{0^{+}}^{\alpha}}f(t) &=& \ds \frac{f(0)}{\Gamma(1-\alpha)}t^{-\alpha}  +\sum_{k=1}^{N-1}{ A^{k}_{1}(t) f[t_{1},\cdots t_{k+1}]}
\end{array}
\end{eqnarray}

where $A^{k}_{1}(t)$ is defined as

\begin{eqnarray}
\begin{array}{lll}
A^{k}_{1}(t) &=& \ds \sum_{j=1}^{k}{\frac{j!(-1)^{k-j}  S_{k-j}^{k} }{\Gamma(j+1-\alpha)}   t^{j-\alpha}}, \;\;\; \mbox{for}\;\; k=1, \cdots, N-1.
\end{array}
\end{eqnarray}

By similar techniques, the right-sided fractional derivatives, can be rewritten as

\begin{eqnarray}
\widetilde{ {}^{RL}\! D_{T^{-}}^{\alpha}}f(t)= \frac{f(T)}{\Gamma(1-\alpha)}(T-t)^{-\alpha}  + \sum_{k=1}^{N-1}{ B^{k}_{1}(t) f_{T}[t_{1},\cdots t_{k+1}]}.  
\end{eqnarray}

where 

\begin{eqnarray}
B^{k}_{1}(t)=\sum_{j=1}^{k}{ \frac{j! (-1)^{k-j}  S_{k-j}^{k}}{\Gamma(j+1-\alpha)}   (T-t)^{j-\alpha}}\;\;\; \mbox{for}\;\; k=1, \cdots, N-1. 
\end{eqnarray}

Finally, due to the Proposition \ref{Remak0}, we derive the desired result of Theorem.

\begin{remark}

Based the Proposition \ref{Remak0}, the results presented in Theorem \ref{TheoremNewton} can be applied to approximate fractional Riemann--Liouville integrals, as follows

\begin{enumerate}
\item[a)] The approximation of the left-sided Riemann--Liouville fractional derivative of order $0 \leq \alpha\leq 1$ is given by.

\begin{eqnarray}
\widetilde{ {}^{RL}\! D_{0^{+}}^{\alpha}}f(t)  = \frac{t^{-\alpha}f(0)}{\Gamma(1-\alpha)} +\sum_{k=1}^{N-1}{ A^{k}_{1}(t) f[t_{1},\cdots t_{k+1}]}. 
\end{eqnarray}

\item[b)] The approximation of the right-sided Riemann--Liouville  fractional derivative of order $0\leq \alpha \leq 1$ is given by.

\begin{eqnarray}
\widetilde{ {}^{RL}\! D_{T^{-}}^{\alpha}}f(t) = \frac{(T-t)^{-\alpha} f(T)}{\Gamma(1-\alpha)}  + \sum_{k=1}^{N-1}{ B^{k}_{1}(t) f_{T}[t_{1},\cdots t_{k+1}] }.
\end{eqnarray}

\end{enumerate}

\end{remark}

\newpage

%%%%%-------------------------------------------------------------------------------------------

%%%%--------------------------------------------------------------------------------------------

%%%%%%%%%%%%%%%%%%%%%%%%%%%%%%%%%%%%%%%%%%%%%%%%%%%%%%%%%%%%%%%%%%%%%%%%%%%%%%%%%%%%%%%%%%%%%%%%%%%%%%%%%%%%%%%%%%%%%%%%

\subsection{Error estimation for the fractional integral}

%\begin{theorem}[Decays super-exponentially]
%\label{theoremDecay}
%The approximation error of the left-sided fractional integral of order $\beta =1-\alpha \in [0,1]$, as defined in Lemma~\ref{Lemma4}, decays super-exponentially for both Chebyshev and Equidistant nodes
%\end{theorem}

\begin{theorem}[Decays super-exponentially]
\label{theoremDecay}
Let \(f\) be an entire function.
The approximation error of the left-sided fractional integral of order $\beta =1-\alpha \in [0,1]$, as defined in Lemma~\ref{Lemma3}, decays super-exponentially for both Chebyshev and Equidistant nodes.
\end{theorem}

\begin{remark}[Scope and limitations]
\label{remarkDecayScope}
The super-exponential claim in Theorem~\ref{theoremDecay} requires
the entireness assumption (or, more generally, a super-exponential
decay of \(M_N/N!\), where \(M_N:=\max_{[0,T]}|f^{(N)}|\)).
Without this assumption, the claim is false:
for analytic but non-entire functions the error on Chebyshev nodes
decays at best geometrically, and for general smooth data
\(f\in C^N[0,T]\) equidistant nodes suffer from the Runge phenomenon,
so that no exponential or super-exponential rate can be claimed for them.
For general \(f\in C^N[0,T]\) and Chebyshev nodes one only has
\[
\left|I_L^{1-\alpha}f(t)-\widetilde{I_L^{1-\alpha}}f(t)\right|
\;\le\;
\frac{M_N}{\Gamma(2-\alpha)\,N!}\,
\frac{T^{N}}{2^{2N-1}}\,
t^{1-\alpha},
\qquad
M_N:=\max_{s\in[0,T]}|f^{(N)}(s)|,
\]
while for equidistant nodes the corresponding bound is given in
Lemma~\ref{LemmaCaseII}.
\end{remark}

In order to prove this theorem, we begin by establishing several preliminary lemmas required for our analysis. The proof of the theorem is presented in Subsubsection \ref{ProofDecayTheorem}

\begin{lmm}[Case I: Chebyshev Nodes]\label{LemmaCaseI}$\qquad$\\
For any integer $N$, the error in the approximation of the fractional integral in  \eqref{AppRightFracIntegral} (for $\beta =1-\alpha$), evaluated at the Chebyshev nodes, can be estimated as follows:

\begin{eqnarray}
\Big|I_{L}^{1-\alpha} f(t) -\widetilde{ I_{L}^{1-\alpha}} f(t)\Big|
\leq
\frac{M.\ t^{1-\alpha}}{\Gamma(2-\alpha)}
\frac{T^{N}}{N!}\ 2^{2N-1}
\;\;\; \forall \; t\in (0,T),
\end{eqnarray}

where

\begin{eqnarray}
M=\max_{t\in[0,T]} |f^{(N)}(t)|.
\end{eqnarray}

\end{lmm}
%%%%%%%%%%%%%%%%%%%%%%%%%%%%%%%%%%%%%%%%%%%%%%%%%%%%%%%%%%%%%%%%%%%%%%%%%%%%%%%%%%%%%%%%%%%%%%%%%%%%

\begin{proof}
The error in fractional integral approximation can be estimated based on the remaining terms of the polynomial interpolation in equation (\ref{ErrorLagrange}) and applying the fractional integral to $f(t) -P_{N}(t)$, we have

\begin{eqnarray}
\begin{array}{lll}
R_{N}(t)=I_{L}^{1-\alpha} f(t) -\widetilde{ I_{L}^{1-\alpha}} f(t)
= \ds 
\frac{1}{N!}\,\Gamma(1-\alpha)
\int_{0}^{t}
f^{(N)}(\xi_{s})
\frac{Q_{N}(s)}{(t-s)^{\alpha}}\,ds,
\end{array}
\end{eqnarray} 

which implies 

\begin{eqnarray}
R_{N}(t)&\leq & \ds  
\frac{M}{N!\,\Gamma(1-\alpha)}
\int_{0}^{t}
\frac{|Q_{N}(s)|}{(t-s)^{\alpha}}\,ds
= \frac{M}{N!}e_{N}(t).
\end{eqnarray}

Where

\begin{eqnarray}
M=\max_{t \in[0,T]} |f^{(N)}(t)|
\;\;\; \mbox{and}\;\;\; 
e_{N}(t)=\frac{1}{\Gamma(1-\alpha)}
\int_{0}^{t}\frac{|Q_{N}(s)|}{(t-s)^{\alpha}}\,ds.
\label{DefErrorEn}
\end{eqnarray}

To estimate the error term $e_N(x)$, we use a key property of the Chebyshev polynomials. The polynomial $T_N(x) = \cos(N \arccos x)$ has roots $x_1, \dots, x_N$, and its scaled monic form, $2^{1-N}T_N(x)$, minimizes the maximum norm on $[-1,1]$ among all monic polynomials of degree $N$.

\begin{eqnarray}
\max_{[-1,1]}|(x-x_{1})\cdots (x-x_{N})|
=
\max_{[-1,1]}\left|\frac{T_{N}(x)}{2^{N-1}}\right|
\leq \frac{1}{2^{N-1}}.
\end{eqnarray} 

For the interval $(0,T)$, we denote by Chebyshev points for $k=1,\cdots,N$ as follows:

\begin{eqnarray}
t_{k}= \frac{T}{2}(1+x_{k}), 
\;\;\; \mbox{where}\;\;\; 
x_{k}= \cos\left(\frac{\pi (2k-1)}{2N}\right); 
\end{eqnarray}

A similar result to the case of the interval $[-1,1]$, can be obtained for the interval $(0,T)$ as follows.

\begin{eqnarray}
\begin{array}{llll}
\ds \max_{[0,T]}|(t-t_1)\cdots(t-t_N)|
&=& \ds \max_{[-1,1]}\big|
\left(\frac{T}{2}(1+x)- \frac{T}{2}(1+x_{1})\right)\cdots 
\left(\frac{T}{2}(1+x)-\frac{T}{2}( 1+ x_{N})\right)
\big|\\
&=& \ds \left(\frac{T}{2}\right)^N
\max_{[-1,1]}\big|
\left(x- x_{1}\right)\cdots \left(x-x_{N}\right)
\big|
\leq \frac{T^{N}}{2^{2N-1}}.
\end{array}
\label{InfMaxQN}
\end{eqnarray}

Subsequently, it is possible to obtain

\begin{eqnarray}
e_{N}(t) 
\leq  
\frac{T^{N}}{2^{2N-1}}
\frac{1}{\Gamma(1-\alpha)}
\int_{0}^{t}
\frac{1}{(t-s)^{\alpha}}\,ds
=
\frac{1}{\Gamma(2-\alpha)}
\frac{T^{N}}{2^{2N-1}}
t^{1-\alpha}.
\label{DefE_N}
\end{eqnarray}

Therefore, the desired result is obtained.
\end{proof}
%%%%%%%%%%%%%%%%%%%%%%%%%%%%%%%%%%%%%%%%%%%%%%%%%%%%%%%%%%%%%%%%%%%%%%%%%%%%%%%%%%%%%%%%%%%%%%%%%%%%%%%%%%%%%%%%%%%%%%%%

\begin{lmm}[Case II: Equidistant Nodes]\label{LemmaCaseII}$\qquad$\\
For any integer $N$, the error in the approximation of the fractional integral in \eqref{AppLefttFracIntegral} (for $\beta =1-\alpha$), evaluated at the equidistant nodes, 

\begin{equation}
t_{k} =(k-1)h,\;\;\; \mbox{for}\;\;\;  k=1, \cdots, N, 
\;\;\; h=\frac{T}{N-1},
\end{equation}

can be estimated as follows:
 
\begin{equation}
\Big|I_{L}^{1-\alpha} f(t) -\widetilde{ I_{L}^{1-\alpha}} f(t)\Big|
\leq
\frac{M}{4\Gamma(2-\alpha)}
\frac{h^{N}}{N}\,
t^{1-\alpha}
\end{equation}

where 

\begin{equation}
M = \max_{t \in [0,T]} |f^{(N)}(t)|
\;\;\; \mbox{and}\;\;\; 
h=\frac{T}{N-1}.
\end{equation}
\end{lmm}

%%%%%%%%%%%%%%%%%%%%%%%%%%%%%%%%%%%%%%%%%%%%%%%%%%%%%%%%%%%%%%%%%%%%%%%%%%%%%%%%%%%%%%%%%%%%%%%%%%%%

\begin{proof}

Let $j$ be a fixed index in the set $\{1,\ldots,N\}$. Then the index set for $k \in \{1,\ldots,N\}$ can be partitioned as follows:

\begin{equation}
\{1, \ldots, N\} = \{1, \ldots, j-1\}  \cup \{j+2, \ldots, N\}\cup \{j, j+1\}.
\end{equation}

We can then proceed by organizing the proof as follows.

\begin{itemize}

\item For $k=1,\ldots, j-1$,  we observe that:

\begin{equation}
\max_{t \in [t_j,t_{j+1}]} |t - t_k| = |t_{j+1} - t_k| = (j+1 - k)h.
\end{equation}

We then obtain:

\begin{equation}
|t - t_1| \cdots |t - t_{j-1}| \leq (j+1)h \cdots 2h = j! \cdot h^{j-1}.
\end{equation}

\item Now, for $ k = j+2,\ldots,N$, we observe that :

\begin{equation}
\max_{t \in [t_j,t_{j+1}]} |t - t_k|  = |t_k - t_j| = (k - j)h.
\end{equation}

By the same technique used in the first case, we obtain:

\begin{equation}
|t - t_{j+2}| \cdots |t - t_N| \leq 2h \cdots (N-j)h = (N-j)! \cdot h^{N-j-1}.
\end{equation}

\item For the last set, i.e., for $k = j, j+1$, the expression $(t - t_j)(t - t_{j+1})$ is a polynomial of degree 2 whose minimum on the interval $[t_j, t_{j+1}]$ is attained at $\frac{t_j + t_{j+1}}{2}$, which implies

\begin{equation} 
\max_{t \in [t_j, t_{j+1}]} |t - t_j||t - t_{j+1}| = \frac{(t_{j+1} - t_j)^2}{4} = \frac{h^2}{4}.
\end{equation}

\end{itemize}

Then, we have 

\begin{equation}
\max_{t \in [t_{j},t_{j+1}]}|Q_{N}(t)|\leq  \frac{N!}{\binom{N}{j}}\frac{h^{N}}{4}.
\end{equation}

where $\binom{N}{j}$  is the binomial coefficient defined by $ \binom{N}{j}=\frac{N!}{j!(N-j)!}$.

For all $j=1,\ldots, N-1$, the binomial coefficient satisfies

\begin{equation}
 \binom{N}{j} \geq N.
\end{equation}

Therefore, for all $t \in [0,T]$, we have 

\begin{equation}
|Q_{N}(t)|\leq \frac{(N-1)!h^N}{4} . 
\end{equation}

Similarly to the first case, we obtain a bound for the error $e_{N}$:

\begin{equation}
e_{N}(t)  
\leq  
\frac{(N-1)! h^{N}}{4\Gamma(2-\alpha)}t^{1-\alpha}.  
\end{equation}

Since the interpolation error contains the factor $1/N!$, we obtain

\begin{equation}
\Big|I_{L}^{1-\alpha} f(t) -\widetilde{ I_{L}^{1-\alpha}} f(t)\Big|
\leq
\frac{M}{4\Gamma(2-\alpha)} \frac{h^{N}}{N}\, t^{1-\alpha}.
\end{equation}

\end{proof}

%%%%%%%%%%%%%%%%%%%%%%%%%%%%%%%%%%%%%%%%%%%%%%%%%%%%%%%%%%%%%%%%%%%%%%%%%%%%%%%%%%%%%%%%%%%%%%%%%%%%%%%%%%%%%%%%%%%%%%%%

\subsubsection{Proof of Theorem \ref{theoremDecay}}
\label{ProofDecayTheorem}
\begin{proof}

The proof can be deduced from Lemmas~\ref{LemmaCaseI} and~\ref{LemmaCaseII}, as follows. Since \(f\) is entire, for every \(R>0\) the Cauchy estimate gives
\(M_N:=\max_{[0,T]}|f^{(N)}|\le N!\,\max_{|z|=R}|f(z)|/R^N\); choosing \(R\) large enough shows that the growth of \(M_N\) is dominated by the super-exponential decay of the nodal factors \(U_N\) and \(V_N\) below.

\begin{itemize}
\item[Case I:] For the Chebyshev nodes, from Lemma~\ref{LemmaCaseI}, the error of the fractional integral can be estimated by 
\begin{equation}
\Big|I_{L}^{1-\alpha} f(t) -\widetilde{ I_{L}^{1-\alpha}} f(t)\Big|
\leq
\frac{M_N\,t^{1-\alpha}}{\Gamma(2-\alpha)}\, U_{N},
\end{equation}
where
\begin{equation}
U_{N}=\frac{T^{N}}{N!}\,2^{2N-1}.
\end{equation}
From Stirling's formula, we have
\begin{eqnarray}
N! \sim \sqrt{2\pi N}\left(\frac{N}{e}\right)^N;\;\;\;\ \mbox{when}\;\;\ N \; \mbox{tends\ to}\;\; +\infty,
\end{eqnarray}
we obtain 
\begin{eqnarray}
U_{N}
=
\frac{1}{N!}
\frac{T^{N}}{2^{2N-1}}
\sim
\frac{1}{\sqrt{2\pi N}\left(\frac{N}{e}\right)^{N}}
\frac{T^{N}}{2^{2N-1}}
=\frac{2}{\sqrt{2\pi N}}\,a_{N},
\end{eqnarray}
where
\begin{eqnarray}
a_{N}= \left(\frac{c_{*} e}{N}\right)^{N}
\;\;\; \mbox{and}\;\;\; c_{*}=\frac{T}{4}.
\end{eqnarray}
This implies that the decay is super-exponential:
\begin{equation}
U_{N} \sim \frac{2}{\sqrt{2\pi N}}\,e^{- N\log N + N(1+\log c_{*})}.
\label{SuperStability}
\end{equation}

\item[Case II:] For the Equidistant nodes, from Lemma~\ref{LemmaCaseII}, the error of the fractional integral can be estimated by
\begin{equation}
\Big|I_{L}^{1-\alpha} f(t) -\widetilde{ I_{L}^{1-\alpha}} f(t)\Big|
\leq
\frac{M_N}{4\Gamma(2-\alpha)}\, t^{1-\alpha}\, V_{N},
\end{equation}
where
\begin{equation}
V_{N}= \frac{1}{N}\left( \frac{T}{N-1} \right)^{N}.
\end{equation}
Which implies that
\begin{equation}
V_{N}=\frac{1}{N}\exp\big(N(\log T - \log(N-1))\big) \sim \frac{1}{N}\exp(-N\log N + N(1+\log T)).
\end{equation}
Therefore, we obtain the desired decay result.
\end{itemize}

\end{proof}

%%%%%%%%%%%%%%%%%%%%%%%%%%%%%%%%%%%%%%%%%%%%%%%%%%%%%%%%%%%%%%%%%%%%%%%%%%%%%%%%%%%%%%%%%%%

\begin{remark}$\qquad$\\
\begin{enumerate}

\item The collocation method presented in this work has super-exponential stability as $N$ tends to $+\infty$ when the function $f$ is entire (or analytic in a sufficiently large Bernstein ellipse), in both cases (Chebyshev and Equidistant nodes). However, care must be taken with respect to the regularity of the function or the solution of a fractional ordinary differential equation (FODE) or fractional partial differential equation (FPDE): in practice, some functions and solutions may not be entire. In such cases, this approach can still yield good numerical results with a sufficiently small number of collocation points (with at most geometric or algebraic rates, depending on the smoothness).

\item The decay estimate for the fractional derivatives can be easily deduced from the techniques presented in Lemmas~\ref{LemmaCaseI}--\ref{LemmaCaseII}, which demonstrate the robustness of the proposed approach. In practice, we generally do not have control over $f^{(N)}$, as is the case in classical Runge's phenomenon. Therefore, it is recommended to use Chebyshev nodes rather than equidistant nodes.

\end{enumerate}
\end{remark}

%%%%%-------------------------------------------------------------------------------------------

%%%%%-------------------------------------------------------------------------------------------

%%%%%-------------------------------------------------------------------------------------------
\subsection{Fractional differentiation matrix $\textbf{D}^{\alpha}$}
%%%%%-------------------------------------------------------------------------------------------

Next, we determine the differentiation matrix $\textbf{D}^{\alpha}$ of a general fractional order $0\leq \alpha \leq 1$. In fact, exploiting the result of Theorem \ref{TheoremNewton}, one obtains

\begin{eqnarray}
\widetilde{ {}^{C}\! D_{0^{+}}^{\alpha}}f(t)
=\sum_{k=1}^{N-1}{ A^{k}_{1}(t) f[t_{1},\cdots, t_{k+1}]},\;\;\;
\mbox{where}\;\;\;
A^{k}_{1}(t)=\sum_{j=1}^{k}{\frac{j!(-1)^{k-j} S_{k-j}^{k} }{\Gamma(j+1-\alpha)} t^{j-\alpha}}.
\label{EquationAk}
\end{eqnarray}

Consequently, we have

\begin{eqnarray}
\begin{array}{llll}
\widetilde{ {}^{C}\! D_{0^{+}}^{\alpha}}f(t_{i})
=A^{1}_{1}(t_{i}) f[t_{1},t_{2}] + \cdots + A^{N-1}_{1}(t_{i}) f[t_{1},\cdots, t_{N}],
\;\; \mbox{for}\;\; i=2,\cdots, N.
\end{array}
\end{eqnarray}

From the previous relation, we deduce the following linear system

\begin{eqnarray}
\textbf{DF}^{\alpha}= \textbf{D}^{\alpha} \textbf{F}
\end{eqnarray}

where the differentiation matrix $\textbf{D}^{\alpha}$ is defined by

\begin{eqnarray}
\textbf{D}^{\alpha}= \textbf{A}^{\alpha}\textbf{M}_{New}^{-1},
\end{eqnarray}

with

\begin{eqnarray}
\textbf{DF}^{\alpha}= \left(\begin{array}{llll}
\widetilde{ {}^{C}\! D_{0^{+}}^{\alpha}}f(t_{2})\\
\vdots\\
\widetilde{ {}^{C}\! D_{0^{+}}^{\alpha}}f(t_{N})\\
\end{array}
\right),\;\;
\textbf{A}^{\alpha}=\left(\begin{array}{llll}
A^{1}_{1}(t_{2}) & \cdots & A^{N-1}_{1}(t_{2}) \\
\vdots & & \vdots\\
A^{1}_{1}(t_{N}) & \cdots & A^{N-1}_{1}(t_{N}) \\
\end{array}
\right),\;\;\;\;
\textbf{F}=\left(\begin{array}{llll}
f(t_{2})-f(t_{1}) \\
\vdots\\
f(t_{N})-f(t_{1}) \\
\end{array}
\right),
\label{EqAalpha}
\end{eqnarray}

and $\textbf{M}_{New}^{-1}$ is the inverse of the Newton lower triangular matrix defined in \eqref{MatrixNewton}.

Contrary to the results in \cite[when $\alpha=0$]{Mohammadreza}, our differentiation matrix coincides with the classical differentiation matrix when $\alpha=0$ and $\alpha=1$.

\begin{theorem}
Given $0\leq \alpha \leq 1$ and a collocation set containing \(t_1=0\), the fractional differentiation matrix $\textbf{D}^{\alpha}$ satisfies the following properties:
\begin{itemize}
\item When $\alpha=0$, $\textbf{D}^{0}$ coincides with the identity matrix acting on the difference vector \(\textbf{F}\).
\item When $\alpha=1$, $\textbf{D}^{1}$ coincides with the reduced classical differentiation matrix (the block associated with \(t_2,\dots,t_N\), acting on \(\textbf{F}\)) if we choose Chebyshev–Gauss–Lobatto (CGL) collocation points, corresponding to \cite[page 50]{Trefethen}.
\end{itemize}
\end{theorem}

\begin{proof}
The proof of this theorem is carried out in two cases, as follows.
\begin{itemize}
\item \textbf{First case:} when $\alpha=0$, using \eqref{EquationProd} with $u=t_{n}$, one computes $A^{k}_{1}(t_{n})$ for $k=1, \ldots, N-1$ and $n=2, \ldots, N$:
\begin{eqnarray}
\begin{array}{llll}
A^{k}_{1}(t_{n})
&=&\ds\sum_{j=1}^{k}{\frac{j!(-1)^{k-j} S_{k-j}^{k} }{\Gamma(j+1)} t_{n}^{j}}
=\ds\sum_{j=1}^{k}{(-1)^{k-j} S_{k-j}^{k} t_{n}^{j}}
= Q_{k}(t_{n}) -(-1)^{k}S_{k}^{k}.
\end{array}
\end{eqnarray}
Since \(t_1=0\), one has \(S_{k}^{k}=t_1t_2\cdots t_k=0\), and therefore \(A^{k}_{1}(t_{n})=Q_{k}(t_{n})\). Moreover \(Q_k(t_n)=0\) for \(k\ge n\), so \(\textbf{A}^{0}=\textbf{M}_{New}\) and \(\textbf{D}^{0}=\textbf{I}_{N-1}\). Note that \(\textbf{D}^{0}\) acts on \(\textbf{F}\), so \(\textbf{D}^{0}\textbf{F}=\textbf{F}\) gives \(f(t_n)-f(t_1)=f(t_n)-f(0)\), which is exactly the Caputo limit \(\lim_{\alpha\to 0^+}{}^C D_{0^+}^{\alpha}f(t)=f(t)-f(0)\).
This result demonstrates the stability of our approach when $\alpha$ is close to zero.

\item \textbf{Second case:} when $\alpha=1$, substituting $\alpha=1$ into \eqref{EquationAk} gives
\begin{eqnarray}
\begin{array}{llll}
A^{k}_{1}(t_{n})
&=&\ds\sum_{j=1}^{k}{\frac{j!(-1)^{k-j} S_{k-j}^{k} }{\Gamma(j)} t_{n}^{j-1}}
=\ds\sum_{j=1}^{k}{j(-1)^{k-j} S_{k-j}^{k} t_{n}^{j-1}}
= Q_{k}^{\prime}(t_{n}).
\end{array}
\end{eqnarray}
Then, for $n=2, \cdots,N$,
\begin{eqnarray}
\widetilde{ {}^{C}\! D_{0^{+}}^{1}}f(t_{n})
=\sum_{k=1}^{N-1}{Q_{k}^{\prime}(t_{n}) f[t_{1},\cdots,t_{k+1}]}
=P_{N}^{\prime} (t_{n}),
\end{eqnarray}
where $P_{N}$ is the Lagrange/Newton interpolation polynomial.

By construction of the Chebyshev differentiation matrix from the derivatives of the Lagrange interpolation polynomial evaluated at Chebyshev–Gauss–Lobatto collocation points,
\begin{eqnarray}
\textbf{D}_{Cheb}\textbf{V} =P_{N}^{\prime},
\end{eqnarray}
where $P_{N}^{\prime}$ is the vector containing the first approximate derivative at each point, $\textbf{V}=(f(t_1),\dots,f(t_N))^T$, and $\textbf{D}_{Cheb}$ is the differentiation Chebyshev matrix. This matrix is a valuable tool in numerous numerical problems \cite{Trefethen, Aouadi1, Aouadi2}. Since the rows of $\textbf{D}_{Cheb}$ sum to zero (the derivative of a constant vanishes),
\[
\textbf{D}^{1}=\textbf{D}_{Cheb}^{(2:N,2:N)}-\mathbf{1}\,\mathbf{e}_1^{T}\textbf{D}_{Cheb}^{(2:N,\cdot)},
\]
i.e. \(\textbf{D}^{1}\) is the \((N-1)\times(N-1)\) block of \(\textbf{D}_{Cheb}\) obtained by deleting the row and column corresponding to \(t_1=0\), acting on the difference vector \(\textbf{F}\). Hence \(\textbf{D}^{1}\textbf{F}=\textbf{D}_{Cheb}\textbf{V}\).
\end{itemize}

The theorem's result indicates the stability of our approach near $0$ and $1$, and highlights that the matrix employed in our approach is an extension of the classical differentiation matrix to fractional derivatives.
\end{proof}

%%%%%%%%%%%%%%%%%%%%%%%%%%%%%%%%%%%%%%%%%%%%%%%%%%%%%%%%%%%%%%%%%%%%%%%%%%%%%%%%%%%%%%%%%%%%%%%%%%%%%%%%
\section{Numerical investigation and some important applications} 
\label{Section4}
%%%%%%%%%%%%%%%%%%%%%%%%%%%%%%%%%%%%%%%%%%%%%%%%%%%%%%%%%%%%%%%%%%%%%%%%%%%%%%%%%%%%%%%%%%%%%%%%%%%%%%%%

This section presents several numerical applications to demonstrate the effectiveness of the proposed method in this article. Comparison of the obtained results with those from other approaches, such as \cite{Ref1, Ref2}, clearly indicates that the proposed approach is more effective.

We are now ready to present the numerical algorithm for computing the fractional differentiation matrix. Given a fixed fractional order $0 \leq \alpha \leq 1$ and a set of discretization points $\big\{t_{1},\cdots, t_{N}\big\}$ on the interval $(0,T)$ for a continuous function $f(t)$, the algorithm proceeds as follows:

\begin{algorithm}[H]
\caption{Fractional differentiation matrix $\textbf{D}^{\alpha}$} 
\begin{algorithmic}

\item[] \textbf{Step 0.} For a fixed $T$, choose $N$ discretization points $t_1, \ldots, t_N$ of the interval $(0,T)$ with \(t_1=0\) (endpoint-including grid).

\textbf{Step 1.} Compute the Newton's matrix $\textbf{M}_{New}$ and its inverse $\textbf{M}_{New}^{-1}$ defined in \eqref{MatrixNewton}.\\ 

\textbf{Step 2.} Compute the matrix $\textbf{A}^{\alpha}$ defined in \eqref{EqAalpha}.\\
\textbf{Step 3.} Compute the fractional differentiation matrix defined by the product  $\textbf{D}^{\alpha}=\textbf{A}^{\alpha} \textbf{M}_{New}^{-1}$. \\
%\ENDFOR
\end{algorithmic}
\end{algorithm}

Note that the choice of collocation points $\big\{t_{1}, \cdots, t_{N}\big\}$ is generally arbitrary. However, in this paper, we have chosen to use equidistant points, along with the well-known collocations defined by the Chebyshev roots and by the Chebyshev–Gauss–Lobatto (CGL) points (the latter are the extrema of the Chebyshev polynomial, not its roots). The collocation expressions are provided below:

\begin{itemize}
\item \textbf{Equidistant points}

\begin{equation}
t_{k}=\frac{(k-1) T}{N-1}, \;\; \mbox{for}, \;\; k=1,\cdots, N. 
\end{equation}

\item \textbf{Chebyshev roots}
 
\begin{equation}
t_{k}=\left( 1+ \cos \big(\frac{2k-1}{2N} \pi\big) \right) \frac{T}{2}, \;\; \mbox{for}, \;\; k=1,\cdots, N. 
\end{equation}

We recall that these nodes do not include the endpoints \(0\) and \(T\), so the boundary term \(f(0)\) in Lemma~\ref{Lemma4} is not exactly \(f(t_1)\). If the modified grid is used in Tables~\ref{tableExam21}--\ref{table3}, where the two extreme roots are replaced by \(0\) and \(T\), it should be defined explicitly as
\[
t_1=0,\qquad t_N=T,\qquad
t_k=\frac{T}{2}\left(1-\cos\frac{(2k-1)\pi}{2N}\right),
\quad k=2,\ldots,N-1,
\]
and referred to as the \emph{modified Chebyshev-root grid}. Otherwise the tables must be recomputed with the standard roots.

\item \textbf{Chebyshev-Gauss-Lobatto (CGL) points}

\begin{equation}
t_{k}=\left(1-\cos\big(\frac{k-1}{N-1}\pi\big)\right) \frac{T}{2}, \;\; \mbox{for}, \;\; k=1,\cdots, N. 
\label{CGLPoints}
\end{equation}

\end{itemize}

%%%%%%%%%%%%%%%%%%%%%%%%%%%%%%%%%%%%%%%%%%%%%%%%%%% Example 1 %%%%%%%%%%%%%%%%%%%%%%%%%%%%%%%%%%%%%%%%
\subsection{Fractional Differentiation Matrix Validation}
%%%%%%%%%%%%%%%%%%%%%%%%%%%%%%%%%%%%%%%%%%%%%%%%%%%%%%%%%%%%%%%%%%%%%%%%%%%%%%%%%%%%%%%%%%%%%%%%%%%%%%

\begin{Example} We choose a first example to illustrate the validation of the proposed approach. Consider $g(t)=\exp(2t)$ for $0<\alpha<1$; we can compute the exact Caputo fractional derivative of order $\alpha$ using the method described in \cite{Ref26}.

\begin{eqnarray}
{}^{C}\! D_{0^{+}}^{\alpha}g(t)= 2t^{1-\alpha} E_{1,2-\alpha}(2t),
\end{eqnarray}
where $E_{\mu, \nu}(z)$ is the Mittag--Leffler function with two parameters defined by \cite{Kilbas}
\begin{eqnarray}
E_{\mu, \nu}(z)=\sum_{n=0}^{+\infty}\frac{z^n}{\Gamma(\nu +n\mu)}.
\end{eqnarray}
In particular, at \(\alpha=0\) this formula reduces to
\(2t\,E_{1,2}(2t)=e^{2t}-1=g(t)-g(0)\), which is consistent with the
convention \(\mathbf{D}^{0}\mathbf{F}=\mathbf{F}\) acting on the
difference vector \(\mathbf{F}\) introduced in the previous section.

The algorithm developed in this paper is implemented using three different sets of collocation points: Equidistant points, Chebyshev roots, and Chebyshev--Gauss--Lobatto (CGL) points. For the Chebyshev-root computations reported in Tables~\ref{tableExam21}--\ref{tableExam23}, we use the \emph{modified Chebyshev-root grid} defined in the previous section, in which the two extreme roots are replaced by the endpoints \(0\) and \(T\); this modification is required by the boundary term \(f(0)\) in Lemma~\ref{Lemma4}. The pure Chebyshev roots (without endpoint replacement) do not contain \(0\) and are not used in these tables.
To quantify the accuracy of the numerical approximation, we define the maximum absolute error as
\begin{eqnarray}
Err(\alpha, N):=\max_{1\leq k \leq N} |{}^{C}\! D_{0^{+}}^{\alpha}f(t_{k}) - \widetilde{ {}^{C}\! D_{0^{+}}^{\alpha}f}(t_k) |.
\end{eqnarray}
With the convention that at \(t_1=0\) both the exact and the approximate Caputo derivatives vanish for \(0<\alpha<1\); equivalently, the maximum can be taken over \(k=2,\dots,N\).

We now examine the convergence of the numerical scheme as the number of discretization points $N$ increases. Tables \ref{tableExam21}, \ref{tableExam22}, and \ref{tableExam23} report the maximum absolute errors for $N=5$, $N=10$, and $N=20$, respectively. As expected, the error decreases significantly with increasing $N$, which demonstrates the super-exponential convergence of the method for entire data (and geometric decay for analytic data, in accordance with Theorem~\ref{theoremDecay}).

\begin{table}[H]
\begin{tabular}{|c|ccc ccc|ccccc|}
\hline
Collocation \textbackslash $\alpha $ & 0 &  0.2 &  0.4 &  0.6  & 0.8 &  0.9  \\
\hline 
\hline
Equidistant points & 1.7764e-15 & 0.0022488 & 0.0076329 & 0.019043 & 0.0415 & 0.059334 \\ 
\hline
Chebyshev roots & 1.7764e-15 & 0.0017188 & 0.0060768 & 0.015713 & 0.035329 & 0.051222 \\ 
\hline
CGL points & 1.7764e-15 & 0.0013949 & 0.0041617 & 0.010295 & 0.025287 & 0.038023 \\ 
\hline  
\end{tabular}
\caption{Maximum absolute error $Err(\alpha, N)$ computed with $N=5$ discretization points. The Chebyshev-root row uses the modified grid with endpoints \(0\) and \(T\).}
\label{tableExam21}
\end{table}

\begin{table}[H]
\begin{tabular}{|c|ccc ccc|ccccc|}
\hline
Collocation \textbackslash $\alpha $ & 0 &  0.2 &  0.4 &  0.6  & 0.8 &  0.9  \\
\hline 
\hline
Equidistant points & 1.7764e-15 & 1.0244e-08 & 4.1227e-08 & 1.2357e-07 & 3.2651e-07 & 5.1542e-07 \\ 
\hline
Chebyshev roots & 1.7764e-15 & 2.1423e-09 & 9.8833e-09 & 3.3466e-08 & 9.871e-08 & 1.6399e-07 \\ 
\hline
CGL points & 1.7764e-15 & 1.6655e-09 & 5.6499e-09 & 1.3906e-08 & 3.874e-08 & 6.8428e-08 \\ 
\hline 
\end{tabular}
\caption{Maximum absolute error $Err(\alpha, N)$ computed with $N=10$ discretization points. The Chebyshev-root row uses the modified grid with endpoints \(0\) and \(T\).}
\label{tableExam22}
\end{table}

\begin{table}[H]
\begin{tabular}{|c|ccc ccc|ccccc|}
\hline
Collocation \textbackslash $\alpha $ & 0 &  0.2 &  0.4 &  0.6  & 0.8 &  0.9  \\
\hline 
\hline
Equidistant points & 2.2204e-15 & 6.7502e-14 & 8.8818e-13 & 4.7464e-12 & 4.043e-12 & 1.7288e-11 \\ 
\hline 
Chebyshev roots & 1.7764e-15 & 4.4409e-15 & 7.1054e-15 & 7.1054e-15 & 3.1974e-14 & 5.3291e-14 \\ 
\hline 
CGL points & 2.6645e-15 & 2.6645e-15 & 5.3291e-15 & 1.4211e-14 & 3.908e-14 & 1.5987e-14 \\ 
\hline 
\end{tabular}
\caption{Maximum absolute error $Err(\alpha, N)$ computed with $N=20$ discretization points. The Chebyshev-root row uses the modified grid with endpoints \(0\) and \(T\).}
\label{tableExam23}
\end{table}

The results of our study indicate that our method is not only efficient for polynomial functions, as demonstrated in this example. These findings represent a significant improvement over the results reported in \cite[Example 3.2]{Guang}, where the results presented were not stable to respect the order $\alpha$. While \cite{Guang} demonstrated good results for $\alpha=0.9$ and $\alpha=0.1$ with a step size of $h=\frac{1}{5120}$ the errors are $10^{-7}$ and $10^{-11}$, respectively, the proposed approach, even with uniform discretization, outperforms the given results presented in \cite{Guang}. Furthermore, the stability of our results remains consistent for various values of $\alpha$, which makes them even more interesting.
\end{Example}

\begin{Example}
A second example involves a non-polynomial function for which we know the exact fractional derivative; we consider $f(t)=t^{4}\sqrt{t}$, then the left-sided Caputo fractional derivative of order $0\leq \alpha \leq 1$ of $f$ is given by:

\begin{eqnarray}
{}^{C}\! D_{0^{+}}^{\alpha}f(t) =\frac{\Gamma(\frac{11}{2})}{\Gamma(\frac{11}{2} -\alpha)}t^{\frac{9}{2} -\alpha}.
\end{eqnarray}

%%%%%%%%%%%%%%%%%----------------------------------------------------------------

Using the same error definition as in the previous example, we now investigate the convergence behavior of the numerical scheme for different discretization levels. Tables \ref{table1}, \ref{table2}, and \ref{table3} present the maximum absolute errors for $N=10$, $N=15$, and $N=20$, respectively. 
Since \(f(t)=t^{9/2}\) belongs to \(C^{4}[0,T]\) but not to \(C^{5}[0,T]\) (its fifth derivative blows up at \(t=0\)), exponential or super-exponential convergence cannot be expected. A rigorous analysis of the interpolation error, based on an integral representation of \(t^{9/2}\), gives the algebraic rate
\[
Err(\alpha,N)=O\!\left((N-1)^{-9+2\alpha}\right),
\qquad 0<\alpha\le 1.
\]
For instance, for \(\alpha=0.8\) this rate reads \(Err(0.8,N)=O\!\left((N-1)^{-7.4}\right)\). To confirm this predicted algebraic exponent numerically, Table~\ref{tableRateCheck} reports the scaled error \((N-1)^{7.4}\,Err(0.8,N)\) for CGL nodes and increasing values of \(N\): it remains bounded (between \(19\) and \(27\)), which is the expected signature of an algebraic decay of order \(7.4=9-2(0.8)\).

%%%%%%%%%%%%%%%%%----------------------------------------------------------------

\begin{table}[H]
\begin{tabular}{|l|llllll|}
\hline 
Collocation \textbackslash $\alpha $ & 0 &  0.2 &  0.4 &  0.6  & 0.8 &  1  \\ 
\hline 
\hline 
Equidistant points & 1.1102e-16 & 2.4894e-07 & 7.7921e-07 & 2.1682e-06 & 5.6855e-06 & 1.3874e-05 \\ 
\hline 
Chebyshev roots & 3.3307e-16 & 1.197e-07 & 4.6231e-07 & 1.2899e-06 & 3.0512e-06 & 6.3473e-06 \\ 
\hline 
CGL points & 1.1102e-16 & 8.97e-08 & 3.3453e-07 & 9.0653e-07 & 2.3223e-06 & 5.8862e-06 \\ 
\hline 
\end{tabular}
\caption{Maximum absolute error $Err(\alpha, N)$ computed with $N = 10$ discretization points.}
    \label{table1}
\end{table}

\begin{table}[H]
\begin{tabular}{|c|ccc ccc|ccccc|}
\hline
Collocation \textbackslash $\alpha $ & 0 &  0.2 &  0.4 &  0.6  & 0.8 &  1  \\
\hline 
\hline
Equidistant points & 1.7764e-15 & 1.0903e-08 & 3.6215e-08 & 8.3977e-08 & 2.2014e-07 & 6.0179e-07 \\ 
\hline
Chebyshev roots & 8.8818e-15 & 2.7568e-09 & 1.2462e-08 & 4.0675e-08 & 1.1244e-07 & 2.729e-07 \\ 
\hline
CGL points & 2.8866e-15 & 1.671e-09 & 7.3785e-09 & 2.367e-08 & 7.3775e-08 & 2.2257e-07 \\ 
\hline 
\end{tabular}
\caption{Maximum absolute error $Err(\alpha, N)$ computed with $N=15$ discretization points.}     
    \label{table2}
\end{table}

\begin{table}[H]
\begin{tabular}{|c|ccc ccc|ccccc|}
\hline
Collocation \textbackslash $\alpha $ & 0 &  0.2 &  0.4 &  0.6  & 0.8 &  1  \\
\hline 
\hline
Equidistant points & 1.7772e-12 & 1.4606e-09 & 5.0633e-09 & 1.2161e-08 & 2.7142e-08 & 8.0017e-08 \\ 
\hline
Chebyshev roots & 8.5587e-13 & 2.1147e-10 & 1.0708e-09 & 3.9138e-09 & 1.2112e-08 & 3.289e-08 \\ 
\hline
CGL points & 7.8154e-12 & 1.1425e-10 & 5.6858e-10 & 2.0557e-09 & 7.2855e-09 & 2.4814e-08 \\ 
\hline 
\end{tabular}
    \caption{Maximum absolute error $Err(\alpha, N)$ computed with $N=20$ discretization points.}
    \label{table3}
\end{table}

\begin{table}[H]
\centering
\begin{tabular}{|c|ccccc|}
\hline
$N$ & 10 & 15 & 20 & 40 & 80\\
\hline
$Err(0.8,N)$ & $2.3223\times10^{-6}$ & $7.3775\times10^{-8}$ & $7.2855\times10^{-9}$ & $3.3886\times10^{-11}$ & $1.8050\times10^{-13}$\\
\hline
$(N-1)^{7.4}\,Err(0.8,N)$ & 26.75 & 22.35 & 21.15 & 20.13 & 19.90\\
\hline
\end{tabular}
\caption{Verification of the algebraic rate $O((N-1)^{-9+2\alpha})$ for $f(t)=t^{9/2}$ with CGL nodes and $\alpha=0.8$. The scaled error $(N-1)^{7.4}\,Err(0.8,N)$ remains bounded as $N$ grows, confirming the predicted exponent $7.4=9-2(0.8)$.}
\label{tableRateCheck}
\end{table}

The results illustrate the behavior of the method for a function with limited smoothness. Since the fifth derivative of \(f(t)=t^{9/2}\) is not defined at \(t=0\), the standard global interpolation error estimate involving \(f^{(N)}\) on \([0,T]\) does not apply for \(N\ge 5\). Nevertheless, an exact integral representation of the interpolation error shows that \(e(t)=f(t)-P_N f(t)\) is positive near \(0\) and behaves like \(t^{1/2}\) on the first subinterval; applying the Caputo derivative of order \(\alpha\) then yields the algebraic rate \(O((N-1)^{-9+2\alpha})\). The numerical values in Tables~\ref{table1}--\ref{table3} and the scaled errors in Table~\ref{tableRateCheck} are fully consistent with this algebraic estimate, and the method remains accurate for moderate values of \(N\), without exhibiting spectral convergence.

\end{Example}

%%%%%%%%%%%%%%%%%%%%%%%%%%%%%%%%%%%%%%%%%%%%%%%%%% Application 2 %%%%%%%%%%%%%%%%%%%%%%%%%%%%%%%%%%%%%%%%%%%%%%%%%%

\subsection{Application 1: Numerical Approximation of Nonlinear FDEs}
%%%%%%%%%%%%%%%%%%%%%%%%%%%%%%%%%%%%%%%%%%%%%%%%%% Application 2 %%%%%%%%%%%%%%%%%%%%%%%%%%%%%%%%%%%%%%%%%%%%%%%%%%

Now, we consider the fractional differential equation used to test our fractional differentiation matrix. The time-fractional equation of order $\alpha \in (0,1)$ is given by
\begin{equation}
{}^{C}\! D_{0^{+}}^{\alpha} u(t) + u(t) +u^{2}(t) =f(t);\;\;\; \mbox{with} \;\;\ u(0)=0.
\label{Application2Equ}
\end{equation}
We can apply our approach in this example by considering a fixed collocation of $N$-points $\big\{t_1,\dots,t_N\big\}$ with \(t_1=0\), which allows us to obtain the following discretization equation:
\begin{equation}
{\textbf{D}^{\alpha}}  \left[ {\textbf{U}_{N}} - u_{0}{\textbf{1}}\right]   + {\textbf{U}_{N}} +  \textbf{U}_{N}\odot\textbf{U}_{N}={\textbf{F}};
\label{Equation46}
\end{equation}
where $\odot$ denotes the Hadamard (element-wise) product. At the collocation points $\{t_2, \ldots, t_N\}$, the vectors $\mathbf{U}_N$ and $\mathbf{F}$ represent the solution $u(t)$ and the right-hand side function $f$ of the FDE, respectively. Furthermore, $\mathbf{D}^\alpha$ denotes the fractional differentiation matrix. Equation~\eqref{Equation46} can then be written as the following linear system.
\begin{equation}
\mathcal{A}\times  {\textbf{U}_{N}} + \textbf{U}_{N}\odot \textbf{U}_{N} = \mathcal{F} ;\;\;\; \mbox{where}\;\;\ \mathcal{A} ={\textbf{D}^{\alpha}} + {\textbf{I}_{N}} 
\label{NonLinearSystem}
\end{equation}
where $\mathcal{F} := \mathbf{F} + u_0 \mathbf{D}^{(\alpha)} \mathbf{1}$, and $\mathbf{I}_{N}$ denotes the $(N-1) \times (N-1)$ identity matrix. Since \(u_0=0\) in this test, \(\mathcal F=\mathbf F\). For fixed collocation points $\{t_1, \dots, t_N\}$, we solve the nonlinear discretized system \eqref{NonLinearSystem} using MATLAB's \texttt{fsolve} function to obtain numerical solutions and compute the maximum absolute error.

\begin{figure}[h!]
\centering 
\begin{eqnarray*}
\begin{array}{lll}
\includegraphics[width=13cm,angle=0]{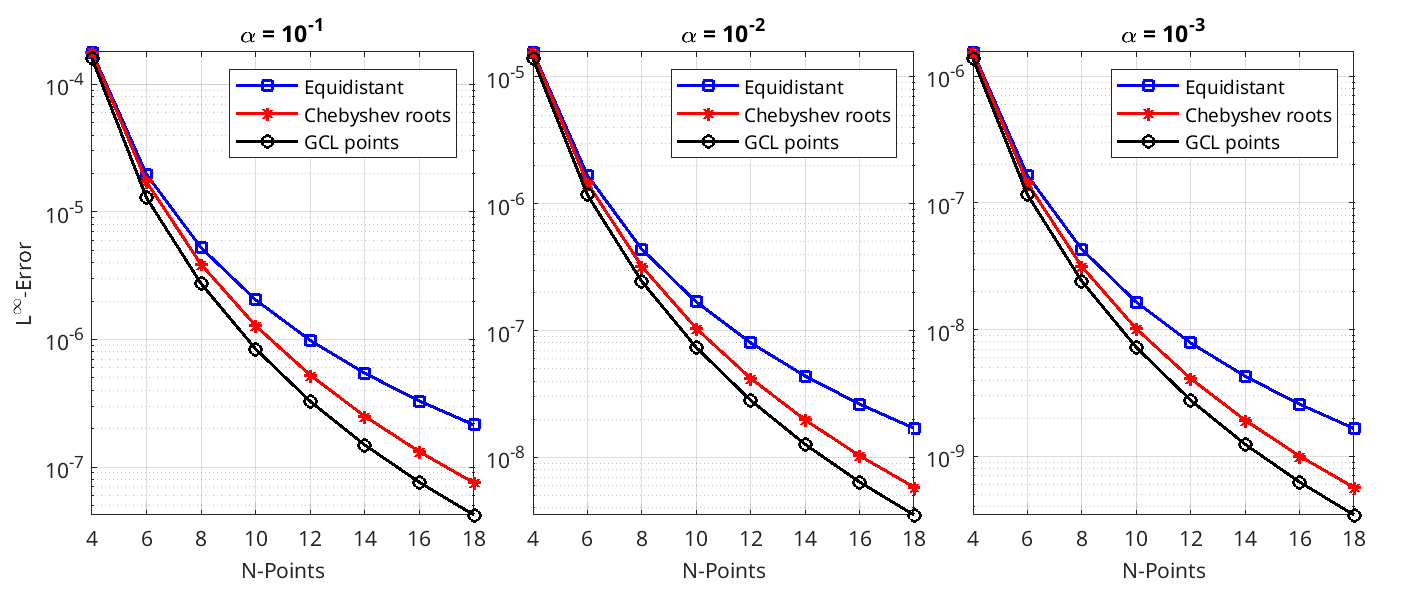}\\
\vspace{-1.0cm}\\
\includegraphics[width=13cm,angle=0]{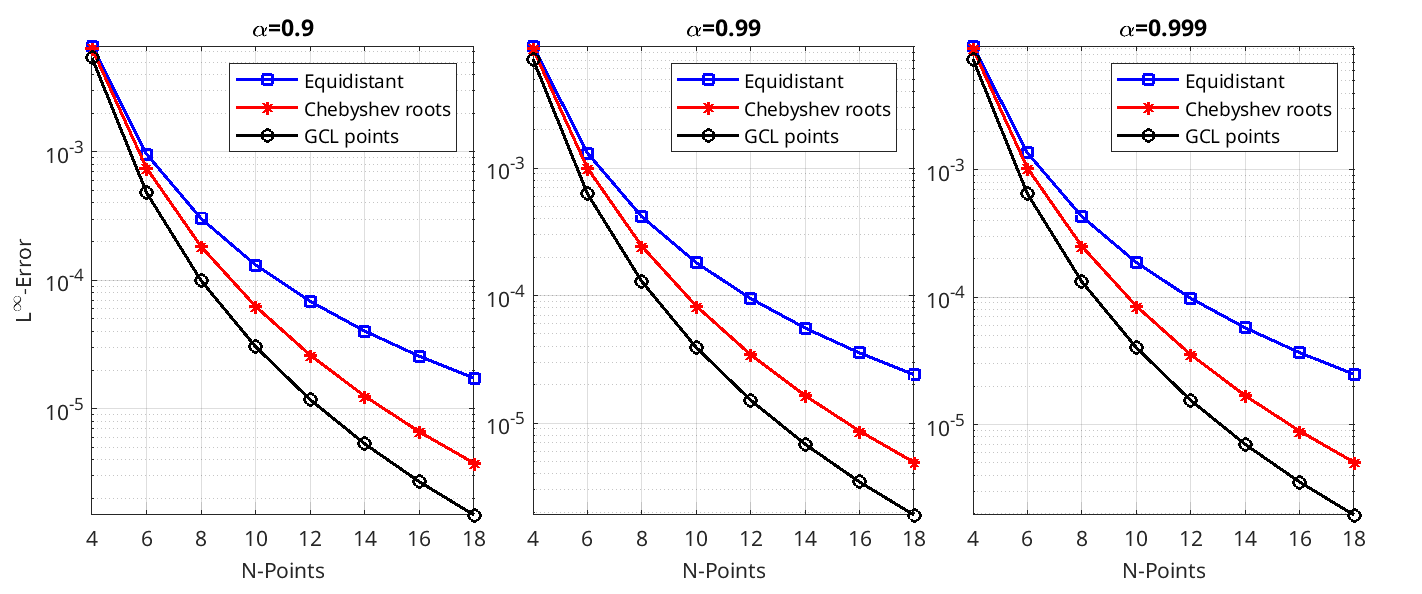}\\
\end{array}
\end{eqnarray*}	
\caption{$L^{\infty}$-norm of the absolute error of the numerical solution to Problem~\eqref{Application2Equ} versus $N$ for different fractional orders $\alpha_1 $ and $\alpha_2$.}
\label{Application2Fig1}
\end{figure}

The $L^{\infty}$ error as a function of $N$ is shown in Figure \ref{Application2Fig1} for various values of $\alpha$. After recomputing with the corrected forcing below, the results demonstrate that the $L^{\infty}$ error decreases from approximately $10^{-6}$ to $10^{-10}$ as $N$ increases from $2$ to $18$.

Let
\[
p:=\frac{43}{18}=2+\frac{7}{18}.
\]
The exact solution is \(u_{\mathrm{exact}}(t)=t^{p}\), and the corresponding forcing term must be
\begin{eqnarray}
f(t)
=
\frac{\Gamma(p+1)}{\Gamma(p+1-\alpha)}t^{p-\alpha}
+t^{p}+t^{2p},
\qquad p=\frac{43}{18},
\label{CorrectedForcing}
\end{eqnarray}
or, equivalently,
\[
f(t)=
\frac{\Gamma(3+\frac{7}{18})}
{\Gamma(3+\frac{7}{18}-\alpha)}
t^{2+\frac{7}{18}-\alpha}
+t^{2+\frac{7}{18}}
+t^{4+\frac{7}{9}}.
\]
The printed version containing only the Caputo-derivative term is incomplete: it leaves the residual \(t^p+t^{2p}\), which equals \(2\) at \(t=1\).

We investigate the limiting behavior as $\alpha \to 0$ and $\alpha \to 1$ by considering $\alpha = 10^{-1},  10^{-2},  10^{-3}$ and $\alpha = 0.9, 0.99, 0.999$, respectively.

In Figure \ref{Application2Fig1}, we show the log-linear $L^{\infty}$-norm of the absolute error of the numerical solution to \eqref{Application2Equ} versus $N$ for different fractional orders $\alpha$, demonstrating algebraic convergence consistent with the limited regularity of \(u_{\mathrm{exact}}\); the first row corresponds to values of $\alpha$ close to $0$, while the second row corresponds to values of $\alpha$ close to $1$.

\begin{remark}
Figure~\ref{Application2Fig1} illustrates the $L^\infty$-error norm $\|u_{\mathrm{app}} - u_{\mathrm{exact}}\|_\infty$ for different values of $\alpha$: the first row corresponds to values of $\alpha$ close to $0$, whereas the second row corresponds to values close to $1$.

\begin{itemize}
\item Although the spectral method presented in \cite{AHBhrawy, Tianyi, Mohammadreza, Ref2} is generally more accurate than finite difference methods, it becomes less reliable when $\alpha$ approaches $0$ or $1$. Due to the decomposition of the numerical data in an orthonormal basis, this method is recommended for sufficiently regular solutions, which is not the case when $\alpha$ is close to $0$.

\item In contrast, the proposed collocation method in this paper relies only on the values $u(t_1), \ldots, u(t_N)$, which are reformulated as a nonlinear matrix system, as in \eqref{NonLinearSystem}. Consequently, it provides accurate results for all values of $\alpha$, including those close to $0$ or $1$, even when only a small number of collocation points is used. For \(u_{\mathrm{exact}}(t)=t^{43/18}\), the observed rate is algebraic, not super-exponential, because \(u_{\mathrm{exact}}\in C^2[0,1]\) but \(u_{\mathrm{exact}}\notin C^3[0,1]\); the stability near \(\alpha=0\) and \(\alpha=1\) refers to the fractional differentiation matrix, not to a super-exponential rate for this particular solution.
\end{itemize}
\end{remark}

%%%%%%%%%%%%%%%%%%%%%%%%%%%%%%%%%%%%%%%%%%%%%%%%%%%%%%%%%%%%%%%%%%%%%%%%%%%%%%%%%%%%%%%%%%
\subsection{Application 2: Numerical Approximation of Fractional PDEs}
%%%%%%%%%%%%%%%%%%%%%%%%%%%%%%%%%%%%%%%%%%%%%%%%%%%%%%%%%%%%%%%%%%%%%%%%%%%%%%%%%%%%%%%%%%

Finally, we extend the application of the new algorithm to the numerical solution of fractional partial differential equations with Caputo fractional derivatives. To confirm the validity of our algorithm, we need to choose collocation points for both the time variable $t$ and the space $x$. We examine time-dependent FPDEs in which the spatial and temporal differential terms are considered as fractional derivatives. Specifically, we consider the fractional advection equation in time and space.

%%%%%%%%%%%%%%%%%%%%%%%%%%%%%%%%%%%%%%%%%%%%%%%%%%%%%%%%%%%%%%%%%%%%%%%%%%%%%%%%%%%%%%%%%%%
\begin{eqnarray}
\begin{array}{llll}
{}^{C}\! D_{t, 0^{+}}^{\alpha_{1}} u(x,t) + v {}^{C}\! D_{x, 0^{+}}^{\alpha_{2}} u(x,t) = f(x,t);\;\;\; x\in (0,1)\;\;\ t\in (0,T),\\
u(0,t)=\varphi(t) \;\;\; t\in(0,T),\\
u(x,0)=\psi(x),  \;\;\; x\in(0,1),
\end{array}
\label{FPDEproblem}
\end{eqnarray}

For $0\leq \alpha_{1}, \alpha_{2} \leq 1$ (with \(\alpha_1,\alpha_2\in(0,1)\) in the computations), the discretisation problem at the collocation points $\big\{t_{1}, \cdots,t_{N_T} \big\}$ for time and $\big\{x_{1}, \cdots,x_{N_x} \big\}$ for space can be written as follows

\begin{eqnarray}
\textbf{D}_{t}^{\alpha_{1}} \big( \textbf{U} -\Psi\big) + v \textbf{D}_{x}^{\alpha_{2}} \big( \textbf{U} - \Phi\big) = \textbf{F},
\label{DiscretEqua}
\end{eqnarray} 

where the block vector solution $\textbf{U}$ is defined as follows

\begin{eqnarray}
\textbf{U}=\left(\begin{array}{llll}
U_{1}\\
\vdots\\
U_{N_x-1}\\
\end{array}
\right);\;\;\; \mbox{for}\;\; k=1,\cdots, N_x-1,\;\;\; U_{k}=\left(\begin{array}{llll}
u(x_{k+1},t_{2})\\
\vdots\\
u(x_{k+1},t_{N_T})\\
\end{array}
\right).
\label{EquationU}
\end{eqnarray}

$\textbf{F}$ is the right-hand side defined as in \eqref{EquationU} (for $u=f$), and

\begin{eqnarray}
\Psi=\left(\begin{array}{llll}
\psi_{1}\\
\vdots\\
\psi_{N_x-1}\\
\end{array}
\right);\;\;\; \mbox{for}\;\; k=1,\cdots, N_x-1,\;\;\; \psi_{k}=\psi(x_{k+1})\left(\begin{array}{llll}
1\\
\vdots\\
1\\
\end{array}
\right)_{N_T-1}.
\label{EquationPHI}
\end{eqnarray}

Similarly, \(\Phi\) is the block vector of boundary values at \(x=0\), repeated for each \(x\)-block:
\[
\Phi_k = \varphi(t_{2:N_T}) \in \mathbb R^{N_T-1},\qquad k=1,\dots,N_x-1.
\]
In the numerical test below we take the homogeneous boundary condition \(\varphi\equiv 0\), so that \(\Phi=0\).
Then, we can write equation \eqref{DiscretEqua} as the following linear system:

\begin{eqnarray}
\mathcal{A}\textbf{U} =\mathcal{F},
\end{eqnarray}

where

\begin{eqnarray}
\mathcal{A}=I_{N_x-1} \otimes \textbf{D}_{t}^{\alpha_{1}} +v\textbf{D}_{x}^{\alpha_{2}}  \otimes I_{N_T-1},
\end{eqnarray}

and

\begin{eqnarray}
\mathcal{F}=  \textbf{F} +  I_{N_x-1} \otimes \textbf{D}_{t}^{\alpha_{1}}.\Psi +v \textbf{D}_{x}^{\alpha_{2}}  \otimes I_{N_T-1}.\Phi.
\end{eqnarray}

The block matrix $\mathcal{A}$ is assembled as in \cite[spectral discretization of the Laplacian (page 69)]{Trefethen}, using different collocation points ${t_1, \dots, t_{N_T}}$ and ${x_1, \dots, x_{N_x}}$. For the numerical test, we choose the initial condition $u(x,0)=x^{4}$, $v=1$, and homogeneous boundary condition \(\varphi\equiv 0\). We recall that for a function $g(t)=\exp(2t)$,
\begin{eqnarray}
{}^{C}\! D_{0^{+}}^{\alpha}g(t)= 2t^{1-\alpha} E_{1,2-\alpha}(2t).
\end{eqnarray}

The right-hand side is taken as

\begin{eqnarray}
f(x,t)= 2t^{1-\alpha_{1}} E_{1,2-\alpha_{1}}(2t) x^{4} +  v \frac{\Gamma(5)}{\Gamma(5 -\alpha_{2})} x^{4 -\alpha_{2}} \exp(2t).
\end{eqnarray}

The exact solution is given by

\begin{eqnarray}
u_{\mathrm{exact}}(x,t)=  x^{4}\exp(2t).
\end{eqnarray}

The following results are obtained via simulation for different collocations $\big\{t_{1},\cdots,t_{N_T}\big\}$ and $\big\{x_{1},\cdots,x_{N_x}\big\}$.
In Figures \ref{Application3Fig1}, \ref{Application3Fig2}, \ref{Application3Fig3}, we show the log-linear $L^{\infty}$-norm of the absolute error of the numerical solution to the fractional partial differential equation \eqref{FPDEproblem} versus $N$ for different fractional orders $\alpha_{1}$ and $\alpha_{2}$, demonstrating super-exponential convergence.

\begin{itemize}

\item Case I: $\alpha_{1} \to 0$ and $\alpha_{2} \to 0$.

\begin{figure}[H]
\centering 
\begin{eqnarray*}
\begin{array}{lll}
\includegraphics[width=18cm, height=6cm]{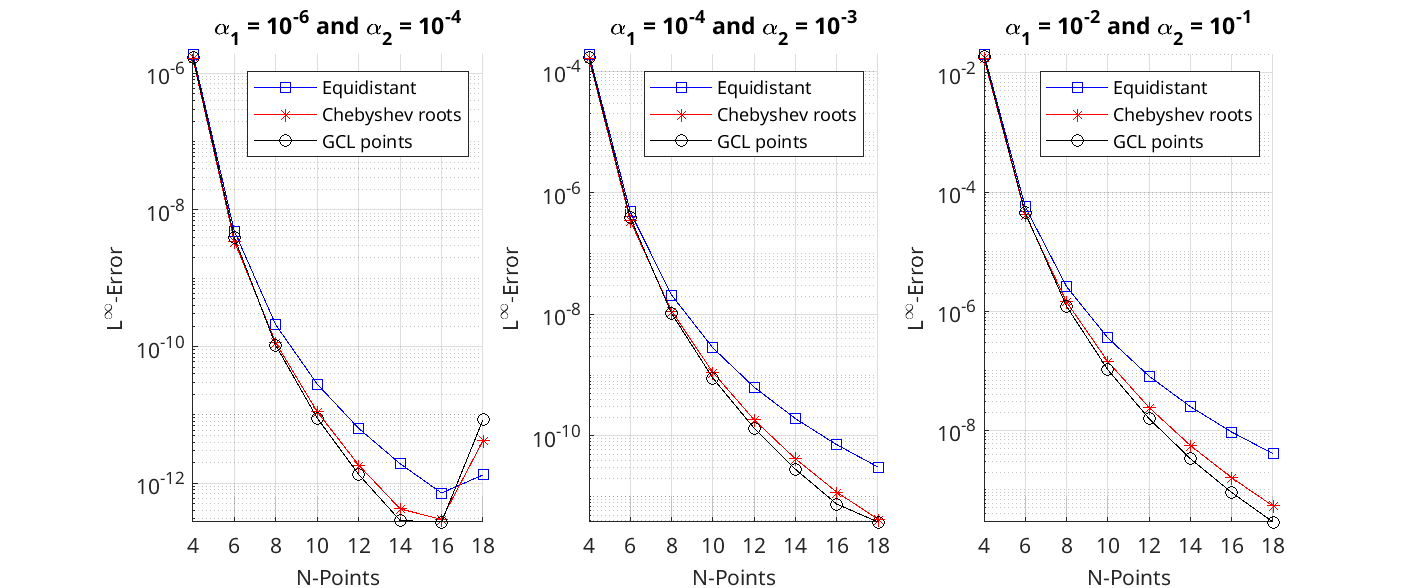}\\
\end{array}
\end{eqnarray*}	
\caption{$L^{\infty}$-norm of the absolute error of the numerical solution to Problem~\eqref{FPDEproblem} versus $N$ for different fractional orders $\alpha_1 $ and $\alpha_2$.}
\label{Application3Fig1}
\end{figure}

\item Case II: $\alpha_{1} \to 1$ and $\alpha_{2} \to 1$.

\begin{figure}[H]
\centering 
\begin{eqnarray*}
\begin{array}{lll}
\includegraphics[width=18cm, height=6cm]{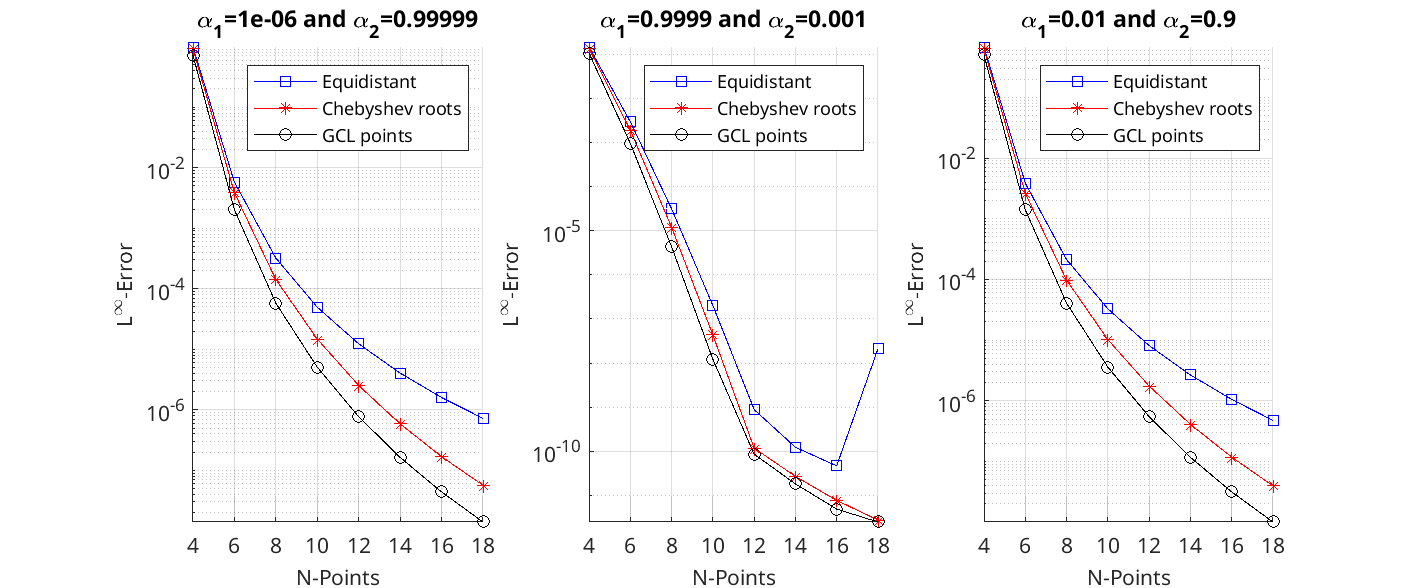}\\
\end{array}
\end{eqnarray*}	
\caption{$L^{\infty}$-norm of the absolute error of the numerical solution to Problem~\eqref{FPDEproblem} versus $N$ for different fractional orders $\alpha_1 $ and $\alpha_2$.}
\label{Application3Fig2}
\end{figure}

\item Case III: $\alpha_{1} \to 0$ and $\alpha_{2} \to 1$.

\begin{figure}[H]
\centering 
\begin{eqnarray*}
\begin{array}{lll}
\includegraphics[width=18cm, height=6cm]{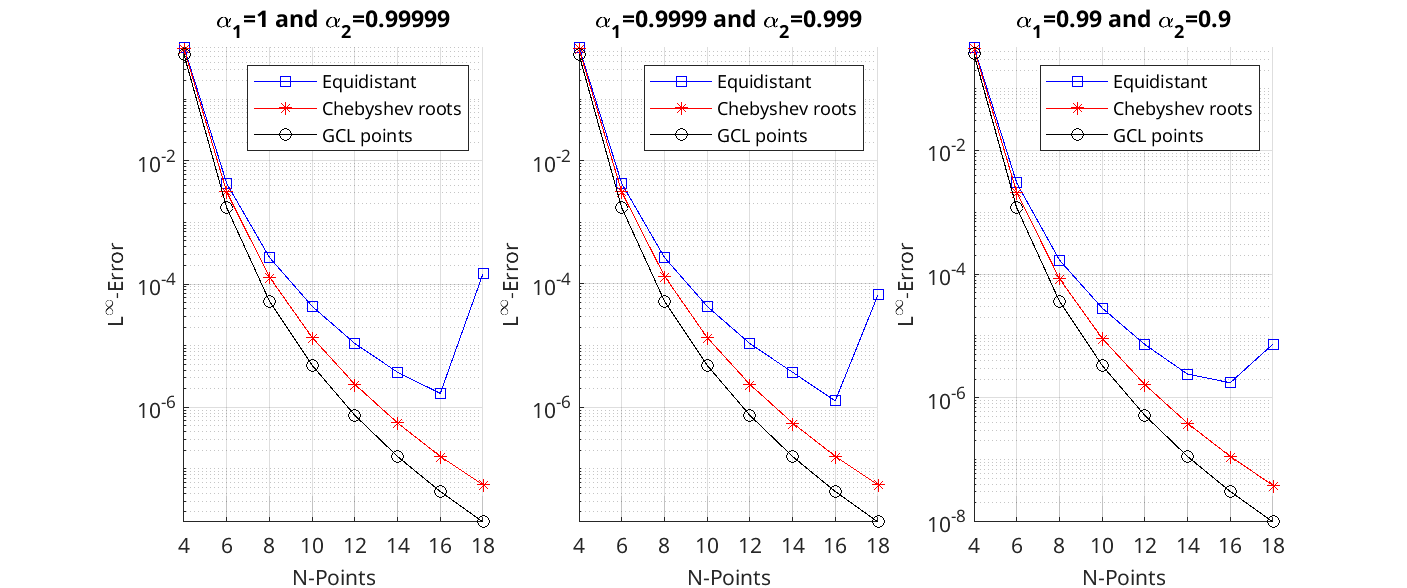}\\
\end{array}
\end{eqnarray*}	
\caption{$L^{\infty}$-norm of the absolute error of the numerical solution to Problem~\eqref{FPDEproblem} versus $N$ for different fractional orders $\alpha_1 $ and $\alpha_2$.}
\label{Application3Fig3}
\end{figure}

\end{itemize}

\begin{remark} $\qquad$\\
From the numerical results obtained in this example of a time--space fractional partial differential equation, which considers different limit cases for the fractional orders $\alpha_1$ and $\alpha_2$ with three tested sets of collocation points, the proposed approach appears more stable than classical numerical methods. In particular, standard approaches tend to exhibit instability when $\alpha$ approaches the limits of the interval $(0,1)$, which is related to the finite difference approximation of the nonlocal kernel in the Caputo derivatives.

On the other hand, the results based on CGL points are more accurate than those obtained using Chebyshev roots or equidistant points in most of the cases presented in this paper. This observation is consistent with classical polynomial interpolation theory, where the choice of points defined in \eqref{CGLPoints} (CGL nodes) minimizes the interpolation error. A similar phenomenon is observed here in the fractional case.
\end{remark}

\section*{Conclusion}
The fractional differentiation matrix presented in this paper, whose error estimates demonstrate its super-stability under the classical regularity assumptions on the solution, provides an efficient approximation of the fractional derivative. In fact, the computation is straightforward, as it reduces to a simple linear multiplication of the solution vector by the matrix $D^{\alpha}$ defined by the proposed algorithm. The numerical experiments demonstrate that the differentiation matrix proposed in this study is not affected by variations in the fractional orders $\alpha$ in the first application for a nonlinear fractional differential equation, and for the Fractional FPD with two fractional derivatives $\alpha_{1}$ for the $x-$ variable and $\alpha_{2}$ to the time variable $t$ derivatives. This confirms the robustness and efficiency of the method. The stability of the approach has been validated through several numerical tests for both linear and non linear FODEs and FPDEs, suggesting that the algorithm can be extended to other types of nonlinear fractional partial differential equations. Moreover, the method can be adapted to handle higher-order derivatives.

On the other hand, the numerical results presented in Figures \ref{Application3Fig1}, \ref{Application3Fig2}, and \ref{Application3Fig3} show that the error begins to increase when the number of collocation points exceeds $N=15$ (as in \ref{Application3Fig1}, \ref{Application3Fig2}). This behavior can be attributed to the growth of the term $\max |f^{(N)}(x)|$ as $N$ increases, which is well known in polynomial interpolation as the Runge phenomenon. In practice, the solutions of fractional ODEs and FPDEs often lack sufficient smoothness to justify the use of a large number of discretization points. Therefore, it is recommended to apply the proposed approach with a moderate number of collocation points, typically around $N \approx 10$, in order to obtain reliable approximate solutions.

%----------------------------------------------------------------------
%                              Bibliographie
%-----------------------------------------------------------------------

\section*{Conflict of interest}
The author declares that there is no conflict of interest.

\section*{Data Availability Statement}
The data used in this study are available.

\section*{ORCID}
ORCID Imed Mahfoudhi https://orcid.org/0000-0003-4629-4158\\

\end{document}